\documentclass[article]{amsart}  

\usepackage{Nyquist_sty}
\usepackage{xcolor}
\usepackage{subcaption}
\usepackage[utf8]{inputenc}

\usepackage{mathtools}
\usepackage{bbm}
\usepackage{bm}
\usepackage{booktabs}
\usepackage{lmodern}
\usepackage{verbatim}

\usepackage{tikz}
\usetikzlibrary{tikzmark, shapes.geometric, shapes.arrows, fit, bending}

\makeatletter
\renewcommand{\l@subsection}{\@tocline{2}{2pt}{3em}{}{}}
\makeatother

\numberwithin{equation}{section}

\newcommand{\R}{\mathbb{R}}
\newcommand{\M}{\mathbb{M}}
\newcommand{\N}{\mathbb{N}} 
\newcommand{\refr}{\text{ref}}
\DeclareMathOperator{\Unif}{Unif}
\newcommand*\diff{\mathop{}\!\mathrm{d}}

\DeclareMathOperator{\lebesgue}{\bm{\lambda}}

\DeclareMathOperator{\FC}{FC}
\DeclareMathOperator{\AC}{AC}
\DeclareMathOperator{\supp}{supp}

\DeclareMathOperator{\sign}{sign}

\DeclareMathOperator{\loc}{loc}
\DeclareMathOperator{\Hess}{Hess}
\DeclareMathOperator{\Pois}{Pois}
\DeclareMathOperator{\ext}{ext}
\newcommand{\inv}{^{-1}}
\newcommand{\Unifpm}{\Unif_{\pm1}}

\newcommand{\ca}[1]{{\color{blue}\textbf{CA}: #1}}
\newcommand{\todo}[1]{{\color{magenta}\textbf{TO DO}: #1}}

\begin{document}   

\title[LDP position-velocity PDMPs]{On empirical-measure large deviations for piecewise deterministic Markov processes}


\author[CA]{Cinja Arndt}
\author[PN]{Pierre Nyquist}
\address[Names]{Chalmers University of Technology and University of Gothenburg}
\curraddr{Department of Mathematical Sciences, Chalmers University of Technology and University of Gothenburg, 412 96, Gothenburg, Sweden}
\email{{cinja@chalmers.se}, {pnyquist@chalmers.se}}
\thanks{}






\subjclass[2010]{}



\begin{abstract} 
In this paper we consider empirical measure large deviations for position-velocity piecewise deterministic Markov processes (PDMPs), arising in applications such as continuous-time Markov chain Monte Carlo (MCMC) sampling. The empirical measures associated with such processes are natural candidates for assessing the performance of a given sampling method, and large deviation results can be used to study for example the speed of convergence to the target measure. We use the weak convergence approach to large deviations and provide a control-theoretic characterisation of deviations from the invariant measure of the underlying process. For a general class of position-velocity PDMPs we prove a large deviation upper bound under assumptions on existence of an appropriate Lyapunov function, and a matching lower bound under an additional approximation condition involving ergodic controlled processes. For the zig-zag process on $\bR ^d$, we verify the assumptions for the upper bound in arbitrary dimension, and the lower-bound assumptions in dimension one. In the one-dimensional setting we also characterise the domain of finite cost for the underlying control problems, compute the optimal controls and derive an explicit formula for the large deviation rate function. 
%
%
\end{abstract}   

\maketitle

\section{Introduction}
\label{sec:intro}
Markov chain Monte Carlo (MCMC) sampling is one of the main computational workhorses for a range of areas, for example physics, chemistry, statistics, biology, engineering and machine learning \cite{AG07, andrieu2003intro, Diaconis09}. Sampling from a given distribution is an essential problem across scientific disciplines, and MCMC methods have therefore become integral tools in modern science. 

Building on ideas from statistical physics \cite{BKW09, PDW12}, in the past decade \textit{piecewise deterministic Markov processes (PDMPs)} have emerged as a new tool for MCMC sampling that potentially mitigate some of the problems faced by many standard samplers. For example, slow convergence and/or a high computational cost per iteration; the two main examples of PDMPs used for MCMC sampling are the zig-zag sampler and the bouncy particle (BPS) sampler \cite{BFR19, BC2018, Mon16, FBPR2018}. These are both examples of position-velocity PDMPs, which are built on the idea of adding a velocity component to the underlying stochastic process. Other examples of position-velocity PDMPs (in the MCMC context) include Randomized Hamiltonian Monte Carlo \cite{BS17}, and the Boomerang sampler \cite{BGKR20}. The addition of the velocity-component leads to non-reversible processes, which is believed to be advantageous from a performance perspective in terms of reducing random walk-type behavior \cite{AL21, DHN00}. 

The theoretical properties of PDMPs have been an active area of research within (applied) probability and statistics for the past decade. However, the performance of the corresponding MCMC methods is still not fully understood. One way to evaluate performance is through the speed of convergence of time averages, which is directly related to the convergence of the underlying empirical measure. Because of this, starting with \cite{DLPD2012} there has been an increasing interest in using empirical-measure large deviations to study MCMC methods \cite{Rey-Bellet2015, Rey-BelletLuc2015Vrfi, Rey-BelletLuc2016ItCo, DDN18, BierkensJoris2016NM, BNS21, MN24, MN26}. 

The study of large deviations for empirical measures dates back to the pioneering work by Donsker and Varadhan \cite{DV1975I, DV1975II, DV1976III}, covering both discrete and continuous time. In the continuous-time setting, the \textit{rate function}, the central object of large deviations (see Section \ref{sec:LDP}), takes the form
\begin{align}\label{eq:DVrateFunction}
    \calI_{DV} (\eta) = \sup_{u \in \calD(L), u>0} \left\{ - \int _E \frac{Lu}{u} \diff\eta \right\},
\end{align}
where $L$ is the generator of the underlying process. In the simulation context it is well known that for rare-event simulation, sample-path large deviations play an important role in evaluating and designing efficient algorithms; see \cite{AG07, BD19} and references therein. In contrast, empirical measure large deviations are much less explored as a tool for analysing Monte Carlo methods. Standard tools for convergence analysis of sampling methods based on ergodic Markov processes instead include: the spectral gap of the underlying dynamics, mixing times, asymptotic variance and functional inequalities, see for example \cite{BR08, Rosenthal03, DHN00, FHP+10, FdSH+93}. Another recent set of tools is that of weak Poincar\'e inequalities, see \cite{ALPW26} and references therein.

For PDMP samplers, quantitative estimates of convergence to equilibrium have been obtained through hypocoercivity, both in the exponential regime \cite{LW22} and, using weak Poincar\'e inequalities, for heavy-tailed targets \cite{ADW21}. In \cite{VR22} Vasdekis and Roberts identify the exact polynomial order of convergence for Student targets for the one-dimensional zig-zag process, and in \cite{VR23} they show that a suitable position-dependent speed can give exponential ergodicity for heavy-tailed targets. Other recent works study the zig-zag and BPS samplers under different scaling limits \cite{BKR22, BKR25, ABR24}.

In \cite{BNS21}, the authors establish a result on empirical-measure large deviations for a class of position-velocity PDMPs, and in particular show that the one-dimensional zig-zag process satisfies the assumptions used in the paper. From this, they prove a result about the excess switching parameter in the zig-zag (see Section \ref{sec:zigzag}). Along with \cite{DLPD2012, DDN18, DupuisWu}, this is an example where the large deviation rate function is used explicitly to gain understanding about the properties and performance of an MCMC method. The results in \cite{BNS21} also run counter to those obtained using a spectral analysis \cite{BL22}, highlighting the difference in considering the convergence of empirical averages and in studying convergence to equilibrium using spectral properties; see also \cite{Rosenthal03, VM20}.

To establish the large deviation results in \cite{BNS21}, the authors use an approach based on the underlying semi-groups and established by Feng and Kurtz \cite{FK2006}. The original results by Donsker and Varadhan, or extensions of them, do not apply to the PDMP setting because the transition probabilities are not sufficiently regular (see \cite{BNS21} for a more in-depth discussion). Still, it is shown in \cite{BNS21} that the rate function for the class of PDMPs considered there is of the Donsker-Varadhan form \eqref{eq:DVrateFunction}. Due to the nature of the approach, the results rely on a number of abstract conditions, some that are highly non-trivial to verify for specific processes. Moreover, even for the one-dimensional zig-zag, the rate function is also only characterised explicitly on the torus and the argument for the optimal excess switching rate is established as a formal limit.

In this paper, we revisit the problem of establishing large deviation results for a class of position-velocity PDMPs, now using the control-theoretic approach to large deviations developed by Dupuis, Ellis, Budhiraja and collaborators; see \cite{Dupuis97, BD19} and references therein. The starting point is a variational representation of the so-called Laplace functional. This in turn relies on considering controlled versions of the original dynamics, in which controls act on the intensities of the velocity changes. In addition to the control-theoretic approach being a powerful method for proving large deviation results in general, it is a natural choice for position-velocity PDMPs. For a prescribed measure, the variational problem expresses the cost of modifying the jump intensities subject to the associated stationary balance equation. Using this framework, we prove a general large deviation principle for a class of position-velocity PDMPs in Theorem \ref{thm:LDP}, with a rate function stated in a control-theoretic form. We verify the required assumptions for the upper bound for the zig-zag process in arbitrary dimension in Theorem \ref{thm:zigzagLDP}. Furthermore, in the same theorem we verify the full LDP for the zig-zag process in dimension one under a strictly positive excess switching intensity. Because the stationary balance equations are sufficiently explicit in the one-dimensional setting, for any measure with finite rate function, we can determine the minimising switching intensities in the associated control problem and thus characterise the measures of finite cost. Under additional assumptions from \cite{BNS21}, in Proposition \ref{prop:ratefcnEquiv1D} we identify the control representation of the rate function with the Donsker-Varadhan version obtained in \cite{BNS21}.

The remainder of the paper is organised as follows. In Section \ref{sec:prelim} we provide the preliminaries needed for the paper: introduce notation and basic definitions, a brief introduction to empirical-measure large deviations and PDMPs, and state the assumptions used for the main results. Next, in Section \ref{sec:abstractLDP} we state the abstract LDP for the empirical measures of a class of position-velocity PDMPs; the main result is Theorem \ref{thm:LDP}. In Section \ref{sec:zigzag} we specialise to the zig-zag process. The proof of Theorem \ref{thm:LDP} is given in Section \ref{sec:proof_abstract}, where it is divided into the proofs of the Laplace upper and lower bounds, respectively. In Section \ref{sec:proof_zigzag} we then prove the results for the special case of the zig-zag process, as stated in Section \ref{sec:zigzag}. Lastly, some auxiliary results are found in Section \ref{sec:auxiliary}.

\section{Preliminaries}
\label{sec:prelim}

In this section we provide the preliminaries necessary to develop the control-theoretic approach of the paper, as well as a brief introduction to large deviations (Section \ref{sec:LDP}) and PDMPs (Section \ref{sec:PDMP}). In Section \ref{sec:assumptions} we state the assumptions used for the abstract LDP.

\subsection{Definitions and notation}
\label{sec:notation}
Throughout, unless otherwise specified, we work on some general filtered probability space $(\Omega, \calA, (\calF_t), \bP)$. Let $E\subset\R^d$ be the state space. For a topological space $\calY$, we take $\calB (\calY)$ to be the corresponding Borel $\sigma$-algebra.
For a locally compact Polish space $B$ let $\calM(B)$ be the set of finite measures on $B$ and $\calP(B)$ the set of probability measures, both with the topology of weak convergence. Let $\calM_{\FC}(B)$ be the space of measures on $B$ such that $\nu(K)<\infty$ for every compact set $K$ and let it be equipped with the topology of vague convergence. We denote the push forward of a measure $\mu$ by a map $f$ by $f_\#\mu$.

We use the common abbreviations a.s. for almost surely and a.e. for almost everywhere. Specific probability measures we will be using are the Dirac distribution $\delta_x$, the uniform distribution $\Unif_{A}$ on a set $A$ and the Poisson distribution $\Pois(a)$ with intensity parameter $a$.

Let $\langle \cdot, \cdot \rangle$ denote the standard Euclidean inner product, $\lebesgue$ the Lebesgue measure, $\T^d$ the $d$-dimensional torus, and $\Hess$ the Hessian. For $a\in\R$ let $a_{+},a_-$ be the positive respectively negative part of $a$. We use $c_i$ for generic constants. We use the convention $\inf\emptyset=\infty$. By the existence of a near minimiser in a set $A\subset B$ for a function $f:B\to\R$ we mean that for every $\ve>0$ there is a $a^*\in A$ such that $f(a^*)\leq \inf_{b\in B}f(b)+\ve$.

Let $C_0(E)$ be the class of continuous functions vanishing at infinity, $C_b(E)$ bounded continuous functions and $W^{1,1}(\R)$ the Sobolev space of weakly differentiable functions with weak derivative in $L^1(\R)$. With $\AC(\R)$ we denote absolutely continuous functions.

Consider a continuous-time Markov process $Y = \{ Y_t \} _{t \geq 0}$. Then $P(t,y,A)$ denotes the transition probabilities associated to $Y_t$. The Markov semigroup is denoted by $P_t$, i.e., $P_tf(z)=\bE_z [f(Y_t)]$ for bounded measurable functions $f$. If we want to specify the inital value $y_0$ then we write $\bP_{y_0}, \bE_{y_0}$. $Y$ is $\pi$-irreducible if for all $y_0\in E$ and $A\in\calB(E)$ with $\pi(A)>0$,
\begin{align*}
    \int_0^\infty P(t,y_0,A)\diff t>0.
\end{align*}
We denote the infinitesimal generator of $Y$ on $C_0(E)$ by $(\calL,\calD(\calL))$, and on $C_b(E)$ by $(L,\calD(L))$. $\calD_{++}(L)$ denotes the functions in $\calD(L)$ which are bounded away from zero.

Let $\ell:[0,\infty)^2\to[0,\infty]$ be defined as
\begin{align}\label{eq:ell}
    \ell(a,b)
    =a\log\frac{a}{b}-a+b,   
\end{align}
where $\ell(0,0)=0$, $\ell(0,b) = b$ for $b>0$, and $\ell(a,0)=\infty$ for $a>0$. Also, let $\ell(r)=\ell(r,1)$ with a slight abuse of notation. Note $\ell(a,b)=b\ell(\frac{a}{b})$ and that $\ell$ is jointly convex. We will also make use of the identity
\begin{align}\label{eq:ell_Legendre}
    \ell(a,b)
    &=\sup_{c\in\R} ac-b(e^c-1),
\end{align}
which has maximiser $c^* = \log (a/b)$ whenever $a,b > 0$. 

For $\nu _0 \in \calM (B)$, we define the \textit{relative entropy} with respect to $\nu _0$, denoted by $\calH (\cdot \parallel \nu _0): \calM (B) \to [0,\infty]$, as the functional
\begin{align}\label{eq:D}
    \re(\nu\parallel\nu_0)= \begin{cases}
        \int_B \ell\Big(\frac{\diff\nu}{\diff\nu_0}(b)\Big)\diff\nu_0(b),&\text{if }\nu\ll\nu_0\\
        \infty,&\text{else}.
    \end{cases}.
\end{align}
Then $\calH (\cdot \parallel \nu _0)$ is convex, lower-semicontinuous and has compact sublevel sets. This can be shown, for example, using the variational representation of relative entropy. Note that $\ell (a,b)$ can then be interpreted as 
\[
    \ell (a,b) = \re(\Pois(a)\parallel\Pois(b)).
\]

\subsection{Empirical-measure large deviations for Markov processes}
\label{sec:LDP}
For a Markov process $Y = \{ Y_t \} _{t \geq 0}$ with state space $E$, we can consider the associated \textit{empirical measure}, or \textit{occupation measure}, up to any time $T$, defined as
\begin{align*}
    \eta_T(A)
    &= \frac{1}{T}\int_0^T \delta _{Y_t} (A) \diff t,\quad A\in\calB(E).
\end{align*}
For each $T >0$, this is an element of $\calP (E)$. Alternatively, we can view $\{ \eta _T \} _{T \geq 0}$ as a stochastic process taking values in $\calP (E)$. 

In the Monte Carlo setting, including MCMC simulation, empirical measures play an important role as they are used to estimate expectations of any given observable: for a given $f \in C_b (E)$, 
\[
    \eta _T (f) = \frac{1}{T} \int _0 ^T f(Y_t) \diff t.
\]
If $Y$ is ergodic and has as its invariant measure $\pi \in \calP (E)$, then, as $T \to \infty$, 
\[
    \eta _T (f) \to \pi (f) = \int _E f(x) \pi(\diff x).
\]
Similarly, if we are interested in estimating some functional of the distribution $\pi$, that will be produced by applying the functional to the empirical measure $\eta _T$. 

In this paper we are interested in a \textit{large deviation principle (LDP)} for $\eta_T$ for $T\to\infty$, which means roughly
\begin{align*}
    \bP(\eta_T\in A)\simeq\exp(-T\inf_{\eta\in A}\calI(\eta))
\end{align*}
for a rate function $\calI:\calP(E)\to[0,\infty]$ with compact level sets, which characterises the exponential decay of the probabilities of sets. Under suitable assumptions there is a unique invariant measure $\pi$ and $\calI(\eta)=0$ if and only if $\eta=\pi$.

Apart from the exponential convergence rate an LDP provides also information about how rare events occur, i.e. for a set $A\subset\calP(E)$ not including the invariant measure the minimiser of the rate function over $A$ gives the most likely behaviour of $\eta_T$ given that it is in $A$, see e.g. (\cite{BD19}, Theorem 1.4).\\

Rigorously an LDP is defined through the LDP upper and lower bound, i.e. for all measurable sets $A\subset\calP(E)$ we have the LDP lower bound
\begin{align*}
    -\inf_{\eta\in A^o}\calI(\eta)
    \leq \liminf_{T\to\infty}\frac{1}{T}\log\bP(\eta_T\in A)
\end{align*}
and the LDP upper bound
\begin{align*}
    \limsup_{T\to\infty}\frac{1}{T}\log\bP(\eta_T\in A)
    \leq -\inf_{\eta\in \bar A}\calI(\eta).
\end{align*}
An LDP can be equivalently characterised via the Laplace principle which is the basis for the weak convergence approach towards LDPs. $\{\eta_T:t\geq0\}$ satisfies a Laplace principle with rate function $\calI$ if for all $F\in C_b(\calP(E))$,
\begin{align}\label{eq:LaplacePrinciple}
    \lim_{T\to\infty}-\frac{1}{T}\log\bE\exp(-T F(\eta_T))
    &= \inf_{\eta\in\calP(E)}\{F(\eta)+\calI(\eta)\}.
\end{align}
The LDP upper bound is equivalent to the Laplace principle upper bound
\begin{align}\label{eq:LDPUpper}
    \liminf_{T \to \infty} -\frac1 T\log\bE\exp(-TF(\eta_T)) \geq\inf_{\eta \in \calP (E)} \{ F(\eta) + \calI (\eta) \}.
\end{align}
and the LDP lower bound is equivalent to the Laplace principle lower bound
\begin{align}\label{eq:LDPLower}
    \limsup_{T \to \infty} - \frac{1}{T} \log \bE\exp(-TF(\eta_T)) \leq \inf_{\eta \in \calP (E)} \{ F(\eta) + \calI(\eta) \}.
\end{align}

\subsection{Piecewise deterministic Markov processes}
\label{sec:PDMP}
In this section we define PDMPs in two different ways. We first give the standard definition in terms of the local characteristics consisting of a vector field, an intensity function and a jump kernel. However, for the control-theoretic framework used here, we will view PDMPs as stochastic differential equations (SDEs) driven by a Poisson random measure (PRM) which we we will introduce afterwards.

A PDMP on $E$ is a c\'adl\'ag Markov process $\{ Y_t\}_{t \geq 0}$ for which the intrinsic definition is via the local characteristics $(\Psi,\l,Q)$: 
\begin{enumerate}[(i)]
    \item a vector field $\Psi$ on $E$; the corresponding flow is denoted by $\Phi(t,y_0)$,
    \item a state dependent measurable intensity $\l:E\to[0,\infty)$, and
    \item a Markov kernel $Q:E\times\calB(E)\to[0,1]$.
\end{enumerate}
If started in $y_0$ at time $t = 0$, the process evolves according to the vector field, until the first random event time $\tau_1$ which is distributed as the first event time in a Poisson process with intensity function $t\mapsto \l(\Phi(t,y_0))$, i.e. according to the survival function
\begin{align*}
\bP_{y_0} (\tau_1 \geq t) = \exp \left( - \int _0 ^t \lambda (Y_s)\diff s \right)
= \exp \left( - \int _0 ^t \lambda (\Phi(s,y_0))\diff s \right).
\end{align*}
At the time $\tau _1$, and more generally at any such event time $\tau _i$, $i \in\N$, the process jumps according to the jump kernel $Q$. Then the process restarts from $Y_{\tau_1}$. \\

Under standard assumptions such as Assumption \ref{cond:PDMPStandardAssumptions}, $Y$ is a strong homogeneous Markov process (\cite{davis93}, Theorem 25.5). A measurable function $f$ on $E$ is in the domain $\calD(\calL^{\ext})$ of the extended generator $\calL^{\ext}$ if there exists a measurable function $g$ such that $t\mapsto g(Y_t)$ is $\bP_y$-a.s. integrable for all $y$ on bounded intervals and
\begin{align*}
    f(Y_t)-f(y_0)-\int_0^t g(Y_s)\diff s
\end{align*}
is a local martingale with respect to the natural filtration. Then $\calL^{\ext} f=g$. It is further characterised in (\cite{davis93}, Theorem 26.14). It is an extension of the infinitesimal generator (\cite{davis93}, p.32) and every bounded and differentiable function is in $\calD(\calL^{\ext})$. For all such functions the extended generator takes the form
\begin{align}
\label{eq:genPDMP}
    \calL^{\ext} f(y) = \langle \Psi (y), \grad f(y) \rangle + \lambda (y) \int _E \left( f(z) - f(y) \right) Q(y, \diff z).
\end{align}
Here, the first term is the transport part and the second term 
corresponds to the jump part. Let $\calL$ be the infinitesimal generator $\calL$ on $C_0(E)$. On $\calD(\calL)$ it agrees with $\calL^{\ext}$.\\

An alternative way to represent a PDMP, and the type of formulation we will use in proving the large deviation results, is via a SDE driven by a PRM. For this, we take a locally compact Polish space $B$ to act as the mark space - an auxiliary space indexing the possible jump types, i.e. we assume that there is a Polish mark space $B$, a finite reference measure $\nu_0\in\calM(B)$ and a continuous map $\beta:E\times B\to E$, such that for all $y\in E$ we have
\begin{align*}
    \l(y)Q(y,\cdot)=(\beta(y,\cdot))_\#(\tilde\l(y,\cdot)\nu_0)
\end{align*}
for a measurable map $\tilde \l : E \times B \to [0, \infty)$ which we also call the intensity of the PDMP. This replaces the more classical assumption of the existence of a common dominating measure for the transition probabilities.

Note that we can recover $\l,Q$ from $\tilde\l$ via $\l(y)=(\tilde\l(y,\cdot)\nu_0)(B)$ and if $\l(y)>0$ then $Q(y,\cdot)=\frac{1}{\l(y)}\beta(y,\cdot)_\#(\tilde\l(y,\cdot)\nu_0)$. For $\l(y)=0$ there is a.s. no event at $y$ such that we can define $Q$ arbitrarily for those.\\
We will keep this notation throughout, i.e., for an intensity $\tilde\phi(b)$ on $B$ with respect to $\nu_0$ (possibly also dependent on other parameters such as $y\in E$ or $t\in[0,\infty)$) the absence of the tilde denotes the over $B$ integrated quantity, $\phi=\int_B\tilde\phi(b)\diff\nu_0(b)$.\\

Having defined the necessary quantities, we can represent the generator also in the following way for suitable test functions $f$,
\begin{align*}
    \calL f(y) = \langle \Psi (y), \grad f(y) \rangle + \int _B \left( f(\beta(y,b)) - f(y) \right) \tilde \l (y,b) \nu _0 (\diff b).
\end{align*}
The control-theoretic approach relies on considering a controlled version of the generator. For $\nu\in\calM(B)$ let
\begin{align*}
    \calL^\nu f(y) = \langle \Psi (y), \grad f(y) \rangle + \int _B \left( f(\beta(y,b)) - f(y) \right)\nu(\diff b).
\end{align*}
In particular, $\calL f(y)=\calL^{\tilde\l(y,\cdot)\nu_0}f(y)$.\\

We now introduce a PRM to construct the PDMP. For that let $\M=\calM_{\FC}([0,\infty)\times B\times [0,\infty))$. Let $\bP$ denote the unique probability measure on $(\M,\calB(\M))$ such that $N:\M\to\M, N(m)=m$ is a Poisson random measure with intensity $\lebesgue\otimes\nu_0\otimes\lebesgue$. Now consider the SDE
\begin{align}
\label{eq:PRMSDE}
    \tilde Y_t 
    &= \tilde Y _0 + \int _0 ^t \Psi (\tilde Y _{s-})\diff s + \int _{[0,t]\times B\times[0,\infty) } \left( \beta(\tilde Y_{s-}, b)- \tilde Y_{s-} \right) \onebold_{[0,\tilde\l(\tilde Y_{s-},b)]}(u) N(\diff s,\diff b, \diff u).
\end{align}

Then we construct the PDMP by taking the solution $\tilde Y$ of \eqref{eq:PRMSDE}. For this construction we make Assumption \ref{cond:wellposed} on the generator $\calL$ (note Lemma \ref{lem:wellPosed}). We therefore use the notation $Y = \{ Y_t \} _{t \geq 0}$ also for the PDMP constructed this way.\\

For the LDP we need furthermore the following two functionals. The first is the local cost function $C:E\times \calM(B)\to[0,\infty]$,
\begin{align}\label{eq:C}
    C(y,\nu)&=\re(\nu\parallel\tilde\l(y,\cdot)\nu_0) = 
    \begin{cases}
        \int\ell\big(\frac{\diff\nu}{\diff\nu_0},\tilde\l(y,b)\big) \diff\nu_0(b),&\text{if } \nu\ll\nu_0\\ \infty,&\text{else}. 
    \end{cases}
\end{align}
Note that $C(y, \nu)$ is convex in $\nu$ and lower semicontinuous due to the continuity of $y\mapsto\tilde\l(y,\cdot)\nu_0$ (see Assumption \ref{cond:markspace}) and lower semicontinuity in both arguments of relative entropy $\re(\cdot\parallel\cdot)$.

For a fixed function $V\in C^1(E)$ (see Assumption \ref{cond:Lyapunov}) we consider the function
\begin{align}\label{eq:g}
    g(y)
    &= \inf\{-\calL^{\nu} V(y) + C(y,\nu): \nu\in\calM(B)\}.
\end{align}
Note that the optimisation problem on the right-hand side of \eqref{eq:g}, for fixed $y\in E$, has minimiser $\nu^*=\tilde\phi^*\nu_0\in\calM(\calB)$ with
\begin{align*}
    \tilde\phi^*(b)
    &= \tilde\l(y,b)\exp(V(\b(y,b))-V(y)).
\end{align*}
Inserting this into the definition of $g$ yields
\begin{align*}
    g(y)
    =& -\inner{\Psi(y)}{\nabla V(y)} -\int \tilde\l(y,b)e^{V(\b(y,b))-V(y)}\nu_0(\diff b) + \l(y).
\end{align*}
In particular, for $e^V\in\calD(\calL)$, we obtain $g(y)=-e^{-V(y)}\calL e^V(y)$.

Moreover, note that $g$ is continuous, as the combination of Lemma \ref{lem:continuousInt}, the continuity of $y\mapsto\tilde\l(y,\cdot)\nu_0$, and the continuity and boundedness of $V\circ\beta$ on $K\times B$ for compact sets $K\subset E$ (see Assumption \ref{cond:statespace}), implies continuity of $y\mapsto\int \tilde\l(y,b)e^{V(\b(y,b))}\nu_0(\diff b)$.



\subsection{Assumptions}\label{sec:assumptions}
Here we state all assumptions we are making in order for the abstract LDP to hold. Assumptions used specifically for the zig-zag process are found in Section \ref{sec:zigzag}.

\begin{assumption}
\label{cond:statespace}
We consider position velocity PDMPs of the form $E=\calX\times\calV$ with $\calX\in\{\R^d,\T^d\}$ and a finite set $\calV\subset\R^d$, representing the set of velocities or indices indicating different vector fields. In the case of $\calX=\R^d$ we make further the assumption that a.s. jumps occur only in the velocity component.
\end{assumption}

Note that we could consider the more general setting where the state space is a compact Riemannian manifold, or the position velocity form $\R^d\times\calV$ with $\calV$ a compact Riemannian manifold. This should not add conceptual difficulties, while making specific derivations more cumbersome. For the sake of simplicity we refrain from working in this more general setting.

\begin{assumption}
\label{cond:PDMPStandardAssumptions}
$ $
\begin{enumerate}[(i)]
    \item There is a unique, global solution for the ODE. Furthermore, let $\Psi\in C_b(E)$.
    \item Integrability of $\l$ along trajectories on finite time intervals: For each $T\in[0,\infty)$
    \begin{align*}
        \int _0^{T}  \l(\Phi(y,s)) \diff s < \infty.
    \end{align*}
    \item The expected number of events in a fixed time interval is finite,
    \begin{align*}
        \bE|\{i\in\N:\tau_i\leq T\}|<\infty.
    \end{align*}
    In particular we have $\tau_n\to\infty$  a.s.
    \item The process a.s.\ changes its state at an event, $Q(y,\{y\})=0$ for all $y\in E$.
\end{enumerate}
\end{assumption}

Note that bounded vector fields exclude certain PDMPs used for MCMC such as Randomized Hamiltonian Monte Carlo, the Bouncy particle sampler with normally distributed refreshments, and the Boomerang sampler. Establishing the relevant empirical-measure large deviation results for such PDMPs is left for future work.

\begin{assumption}
\label{cond:markspace}
$ $
\begin{enumerate}[(i)]
    \item There is a locally compact Polish mark space $B$, a finite reference measure $\nu_0\in\calM(B)$ and a continuous map $\beta:E\times B\to E$, such that for all $y\in E$ we have
    \begin{align*}
        \l(y)Q(y,\cdot)=(\beta(y,\cdot))_\#(\tilde\l(y,\cdot)\nu_0)
    \end{align*}
    for a measurable map $\tilde \l : E \times B \to [0, \infty)$.
    \item $E \ni y\mapsto \tilde\l(y,\cdot)\nu_0\in\calM(B)$ is continuous. In particular, $y\mapsto\l(y)$ is continuous.
\end{enumerate}
\end{assumption}

\begin{assumption}
\label{cond:wellposed}
$ $
\begin{enumerate}[(i)]
    \item The PDMP is a Feller process, i.e. the following hold:
    \begin{itemize}
        \item $\forall t\in[0,\infty),f\in C_0(E): P_tf\in C_0(E)$ (Feller property)
        \item $\lim_{t\to0}\norm{f-P_tf}_\infty=0$ for all $f\in C_0(E)$ (strong continuity)
    \end{itemize}
    \item $C_c^1(E)$ is a core of the generator $(\calL,\calD(\calL))$.
\end{enumerate}
\end{assumption}
Note that in \cite{Holderrieth21} exactly the above assumptions for several PDMPs used in MCMC (zig-zag process, Bouncy particle sample, Randomized Hamiltonian Monte Carlo) are established.\\

We make the following assumptions on the PDMP for the LDP upper bound in terms of the existence of a Lyapunov function and its relation to the intensity. The assumption of such a Lyapunov function is a strong condition pushing the process back towards bounded sets.

\begin{assumption}
\label{cond:Lyapunov}
$ $
\begin{enumerate}[(i)]
    \item There is a Lyapunov function $V\in C^1(E,[0,\infty))$ such that
    \begin{align*}
        g(y)
        &= \inf\{-\calL^{\nu} V(y) + C(y,\nu): \nu\in\calM(B)\}
    \end{align*}
    (see \eqref{eq:g} and below for equivalent expressions) has compact sublevel sets.
    \item There are constants $c_1,c_2$ such that
    \begin{align*}
        \l(y) \leq c_1g(y)+c_2 ,\\
        \int_{B_c}\tilde\l(y,b)^\kappa\diff\nu_c(b) \leq c_1g(y)+c_2,
    \end{align*}
    for a $\kappa>1$ where we split $\nu_0 = \nu_d + \nu_c$ into an atomic part $\nu_d=\sum_{i=1}^n\delta_{b_i}$ and the remaining part $\nu_c$ with $\nu_c(B_d)=0$, where $B_d=\{b_i:i=1,\dots,n\}$ and $B_c:=B\backslash B_d$. 
\end{enumerate}
\end{assumption}

The conditions for the lower bound are of a more abstract nature, and essentially follow in a straightforward fashion from applying the weak convergence approach. We verify these assumptions for the case of the one-dimensional zig-zag process in Section \ref{sec:zigzag}. For $F\in C_b(\calP(E))$ consider, see the right-hand side of \eqref{eq:LaplacePrinciple},
\begin{align}\label{eq:FPlusI}
    \calP(E)\ni\eta\mapsto F(\eta)+\calI(\eta).
\end{align}

\begin{assumption}
\label{cond:nearMinimizer}
The process $Y$ has $\pi$ as its unique invariant measure and $Y$ is $\pi$-irreducible. Moreover, for all $F\in C_b(\mathcal{P}(E))$ there exists a near minimiser $\eta$ of \eqref{eq:FPlusI} and a corresponding near optimal control $\tilde\phi\in\calR_\eta$ of the control problem in \eqref{eq:rateFeedback} with the following properties.
\begin{enumerate}[(i)]
    \item $\eta\not\perp\pi$.
    \item There is a unique strong, non-explosive solution $Y^{\tilde\phi}$ to the SDE \eqref{eq:PRMSDE} for the intensity $\tilde\phi$.
    \item $Y^{\tilde\phi}$ is $\eta$-irreducible.
    \item $\eta$ is invariant for $Y^{\tilde\phi}$.
\end{enumerate}
\end{assumption}

In practice, instead of part (i) of Assumption \ref{cond:nearMinimizer}, one would rather have the stronger condition $\eta\ll\pi$, so that there is a density associated with $\eta$ with respect to $\pi$. A sufficient condition for (ii) is $\int_0^T\phi_t\diff t<\infty$ for all $T$. Conditions (iii) and (iv) are needed for ergodicity. For the invariance, a sufficient condition is as follows: Let $\calL^{\tilde\phi\nu_0}$ be the infinitesimal generator of $Y^{\tilde\phi}$ on $C_0(E)$ and assume $C_c^1(E)$ is a core. Then provided the martingale problem is well posed, the given formal invariance $\int \calL^{\tilde\phi(y,\cdot)\nu_0}f(y)\diff\eta(y)=0$ for all test functions $f\in C_c^1(E)$ implies indeed invariance of $\eta$ by (\cite{EK86}, Proposition 4.9.2). In the case of the zig-zag process and other PDMPs used in MCMC, continuity of the controls $\phi(y)=\int\tilde\phi(\cdot,b)\diff\nu_0(b)$ is sufficient, see \cite{Holderrieth21}.

\section{Abstract LDP for position-velocity PDMPs}
\label{sec:abstractLDP}

We are now ready to state an abstract LDP, and identify the associated rate function in a control-theoretic form, for PDMPs satisfying Assumptions \ref{cond:statespace}-\ref{cond:nearMinimizer}. The main result is stated in Theorem \ref{thm:LDP}, with the proof given in Section \ref{sec:proof_abstract}.


\subsection{Rate function and LDP}\label{sec:LDPabstract}
We first state the rate function, together with its properties, after which we state the LDP for the empirical measure of PDMPs, where we distinguish between which assumptions are needed for the LDP upper and lower bound respectively. Following this, we consider the LDP upper bound in the case of a compact state space more closely for which the conditions for the LDP upper bound simplify significantly.\\

We define the rate function $\calI:\calP(E)\to[0,\infty]$ via
\begin{align}\label{eq:I}
    \calI(\eta)
    &=\inf_{\mu\in\calS_\eta}\int C(y,\nu)\diff \mu(y,\nu),
\end{align}
with
\begin{align*}
    \calS_\eta
    = \Bigg \{\mu\in\calP(E\times\calM(B)):& [\mu]_1=\eta, \int\l(y)\diff[\mu]_1(y)<\infty, \int \nu(B)\diff[\mu]_2(\nu)<\infty, \\
    &\int\re(\nu_{|_{B_c}}\parallel{\nu_c}_{|_{B_c}})\diff[\mu]_2(\nu)<\infty, \\
    &\int(\calL^\nu f)(y)\diff\mu(y,\nu)=0\text{ for all }f\in C_c^1(E) \Bigg\}.
\end{align*}

This agrees with the following feedback control form (Lemma \ref{lem:feedbackControl})
\begin{align}\label{eq:rateFeedback}
    \calI(\eta)
    &= \inf_{\tilde\phi\in\calR_\eta}\int_E\int_B\ell\big(\tilde\phi(y,b), \tilde\l(y,b)\big)\diff\nu_0(b) \diff \eta(y),
\end{align}
where
\begin{align*}
    \calR_\eta
    =\Bigg \{\tilde\phi:&E\times B\to[0,\infty) \text{ measurable}: \int\l(y)\diff\eta(y)<\infty,\int \phi(y)\diff\eta(y)<\infty,\\
    & \int_E\int_{B_c}\ell(\tilde\phi(y,b))\diff\nu_c(b)\diff\eta(y)<\infty,\\
    &\int(\calL^{\tilde\phi(y,\cdot)\nu_0}f)(y)\diff\eta(y)=0\text{ for all }f\in C_c^1(E) \Bigg \}.
\end{align*}
The function $\calI$ in \eqref{eq:I} is convex and has compact sublevel sets (see Lemmas \ref{lem:convexity} and \ref{lem:compactLevelSets}, respectively) and is thus indeed a rate function. The condition 
\begin{align*}
    \int(\calL^{\tilde\phi(y,\cdot)\nu_0}f)(y)\diff\eta(y)=0,
\end{align*}
for all test functions expresses formally the invariance of $\eta$ for the controlled PDMP with intensity $\tilde\phi$. The given control form of the rate function, as in \eqref{eq:rateFeedback}, is dual to the classical Donsker-Varadhan form \eqref{eq:DVrateFunction}. In the general setting it can be verified heuristically that the two versions coincide and in the case of the one-dimensional zig-zag process we prove this rigorously (see Proposition \ref{prop:ratefcnEquiv1D}).

\begin{remark}[Independence of choice of $B,\beta,\nu_0$]
The mark space $B$ and correspondingly $\b,\nu_0,\nu_c,\nu_d$ are not canonically given. However, assuming $\beta(y,\cdot)$ is injective, possibly except on a $\nu_0$-null set, consider
\begin{align*}
    \inf_{\phi,\bar Q}\int \ell(\phi(y),\l(y)) + \phi(y)\re(\bar Q(y,\cdot)\parallel Q(y,\cdot))\diff\eta(y)
\end{align*}
where we take the infimum over measurable $\phi:E\to[0,\infty)$ and jump kernels $\bar Q:E\times\calB(E)\to[0,1]$ such that $\phi,\l\in L^1(\eta),\ \bar Q(y,\cdot)\ll Q(y,\cdot)$ and the invariance condition expressed in terms of $\phi,\bar Q$ holds. 
We can formally see this as an alternative form of the rate function (Lemma \ref{lem:rate_jumpkernelIntensity}). Compare this expression with the control representation of the rate function in \cite{DL15} for pure jump processes.\\
The "formal" part is due to the condition $\int\int_{B_c}\ell(\tilde\phi(y,b))\diff\nu_c(b)\diff\eta(y)<\infty$ in $\calR_\eta$ and correspondingly $\int\re(\nu_{|_{B_c}}\parallel{\nu_c}_{|_{B_c}})\diff[\mu]_2(\nu)<\infty$ in $\calS_\eta$ directly referencing the choice of $B_c$ and $\nu_c$. We could work around this by exchanging the latter by $[\mu]_2(\nu\ll\nu_0)=1$ in $\calS_\eta$ and dropping the former in $\calR_\eta$, which does not affect any of the arguments in the proof.
\end{remark}

\begin{theorem}[LDP]\label{thm:LDP}
Fix $y_0 \in E$ and set $Y_0 = y_0$. Under Assumptions \ref{cond:statespace}, \ref{cond:PDMPStandardAssumptions}, \ref{cond:markspace}, \ref{cond:wellposed} and \ref{cond:Lyapunov} the sequence of empirical measures $\{ \eta _T \} _{T > 0}$ satisfies the large deviation upper bound with speed $T$ and rate function \eqref{eq:I}. Moreover, under the additional Assumption \ref{cond:nearMinimizer} the sequence also satisfies the large deviation lower bound, and thus the full large deviation principle, with the same rate function. 
\end{theorem}

The proof is divided into the proof of the LDP upper bound in Section \ref{sec:proofLDPUpper} and the proof of the LDP lower bound in Section \ref{sec:proofLDPLower}. Before we embark on this, we present an outline of the main steps.

For this abstract setting, the approach and some of the notation follow \cite{DL18}, where empirical measures for diffusions are considered. This is particularly useful when viewing PDMPs through the lens of SDEs, and this perspective enables us to apply many of the arguments from \cite{DL18} also to the PDMP setting. More generally, the weak convergence approach to large deviations is based on the Laplace principle \eqref{eq:LaplacePrinciple}. First, we obtain a suitable control representation of the left-hand side of \eqref{eq:LaplacePrinciple},
\begin{align*}
    -\frac1 T\log\bE\exp(-TF(\eta_T)) 
    = \inf_{\tilde\phi}\bE \Big[F(\bar\eta_T) + \frac1 T\int_0^T\int_B\ell\big(\tilde\phi_t(b),\tilde\l(\bar Y_{t-},b)\big)\diff\nu_0(b)\diff t\Big]
\end{align*} 
which is established in Section \ref{sec:representation}, where we take the infimum over predictable control intensities $\tilde\phi$ and the barred quantities on the RHS denote the controlled versions of the processes. This is based on a representation formula for PRMs and the basis for both the Laplace upper and lower bound. The LDP is then proven through showing convergence of certain controlled versions of the process. Intuitively, the form of the rate function \eqref{eq:rateFeedback} emerges naturally by comparing the above and the right-hand side of the Laplace principle \eqref{eq:LaplacePrinciple}.

For the Laplace upper bound \eqref{eq:LDPUpper}, shown in Section \ref{sec:proofLDPUpper}, we then take a sequence $t_n\to\infty$ and corresponding $\ve_n$-optimal control $\tilde\phi_n$ in the right-hand side of the above representation for $\ve_n\to0$ and consider the joint empirical measure of the controlled process and controls.
We show tightness and a suitable type of uniform integrability, by using the Lyapunov assumption. Then, taking the limit along a subsequence, we establish several properties of this limiting measure through which the rate function emerges naturally. A standard weak convergence argument gives the LDP upper bound.

The proof for the Laplace lower bound \eqref{eq:LDPLower} is only a slight adaptation of the arguments in \cite{BD19}, Ch. 6.8 for Markov chains which we present for the convenience of the reader in Section \ref{sec:proofLDPLower}. We use the feedback control form of the rate function, which together with compactness of level sets and convexity is shown in Section \ref{sec:rateProperties}. By Assumption \ref{cond:nearMinimizer} (which replaces an explicit construction) we can take a sufficiently regular near minimiser $\eta$ of the map $\eta\mapsto F(\eta)+\calI(\eta)$ for $F\in C_b(\calP(E))$ with a corresponding sufficiently regular near optimal control $\tilde\phi$. This allows us to establish ergodicity for the corresponding process and in turn gives the LDP lower bound.\\


On compact sets the Assumption \ref{cond:Lyapunov} for the upper bound simplifies significantly.

\begin{remark}[LDP upper bound for PDMPs on compacts]
Assume $E$ is compact (note the brief remark on compact manifolds after Assumption \ref{cond:statespace}). Then, we can choose $V\equiv 0$ as a Lyapunov function in Assumption \ref{cond:Lyapunov}, which gives $g=0$. Apart from minor technicalities, this leaves to show boundedness of
\begin{align}\label{eq:compact_integrability}
    y\mapsto\int_{B_c}\tilde\l(y,b)^\kappa\diff\nu_0(b)\quad\text{for some } \kappa>1.
\end{align}
In particular this holds if $\tilde\l$ is bounded. Note that $\l\in C(E)$ is bounded, but we also need to make additional assumptions on the jump kernel in order for \eqref{eq:compact_integrability} to hold. We consider a few special cases.
\begin{enumerate}[(i)]
    \item \textbf{Bouncy Particle Sampler on the torus:}
    The Bouncy Particle Sampler \cite{BC2018} can be used as the zig-zag process (see Section \ref{sec:zigzag}) to sample from a given Gibbs measure $\exp(-U(x))\diff x$. Here we consider it on the torus, i.e. $E = \T^d\times S^{d-1}$, with $\Psi(y)= (v,0)$ and intensity 
    \begin{align*}
        \l(x,v)=\l_0(x,v)+\l_{\refr}(x),\quad \text{with }\l_0(x,v)=\inner{v}{\grad U(x)}_+
    \end{align*}
    for $U\in C^1(\T^d),\l_\refr\in C(\T^d)$. In a refreshment step we take a new velocity uniformly from the sphere, otherwise the next velocity is determined via the reflection
    \begin{align*}
        R_xv
        &= v-2\frac{\inner{\nabla U(x)}{v}}{|\nabla U(x)|^2}\nabla U(x).
    \end{align*}
    In terms of the jump kernel for $\l(y)>0$ this is expressed as
    \begin{align*}
        Q(y,\diff y')
        &= \delta_x(\diff x')\Big(\frac{\l_{\refr}(x)}{\l(y)}\Unif_{S^{d-1}}(\diff v') + \frac{\l_0(y)}{\l(y)}\delta_{R_xv}(\diff v')\Big).
    \end{align*}
    Now, let
    \begin{align*}
        B =S^{d-1}\cup\{0\}, \quad B_d=\{0\}\quad
        \nu_0
        = \Unif_{S^{d-1}} + \d_{0},\quad \nu_d=\d_0
    \end{align*}
    and let $\beta:E\times B\to E, \b(y,0)=(x,R_xv)$ and $\b(y,b)=(x,b)$ for $b\neq 0$. Then we have the intensity measure $\tilde\l(y,b)\nu_0(\diff b)$ on $B$ for 
    \begin{align*}
        \tilde\l(y,b) 
        = \begin{cases}
            \inner{v}{\nabla U(x)}_+,&b=0\\
            \l_{\refr}(x),& \text{else}
        \end{cases}
    \end{align*}
    which is bounded.
    \item \textbf{Finite set of velocities or indices:} Let $\calV=\{v_1,\dots,v_m\}$ and $Q(y,\diff y')=q_y(\diff v')\delta_x(\diff x')$ for a family of probability functions on $\calV$ parametrised in $y\in E$. Examples include the PDMP switching between finitely many vector fields, and the zig-zag process on the torus. Let $B=\{1,\dots,m\}, \nu_0=\sum_{i=1}^m\delta_i$ and $\beta(y,i)=(x,v_i)$. Then $\tilde\l(y,i)=\l(y)q_y(v_i)\leq\l(y)$ is bounded.
    \item \textbf{Constant jump kernel:} $Q((x,v),\diff y')=\mu(\diff y')$ for some $\mu\in\calP(E)$. Let $B=E,\beta(y,y')=y',\nu_0=\mu$. Then $\tilde\l(y,y')=\l(y)$ is bounded.
    \item \textbf{Jump kernel constant in velocity:} $Q((x,v),\diff  y')=\delta_x(\diff x')\mu(\diff v')$ for some fixed measure $\mu\in\calP(\calV)$. Let $B=\calV,\beta(y,v')=(x,v'),\nu_0=\mu$. Then $\tilde\l(y,v')=\l(y)$ is bounded. 
\end{enumerate}
Hence, for these examples, with the addition of minor technical assumptions, the LDP upper bound holds.
\end{remark}

\subsection{Discussion}\label{sec:LDPabstract_discussion}
Let us briefly recap the main conditions used in \cite{BNS21} for their LDP for the empirical measure of position velocity PDMPs to hold. The results in \cite{BNS21} are derived using the methods developed by Feng and Kurtz \cite{FK2006}, and the rate function takes the Donsker-Varadhan form \eqref{eq:DVrateFunction}. In the case of a compact state space, the main condition is the existence of a function $u\in \calD_+(L)$ and a real eigenvalue $\beta\in\R$ such that pointwise on $E$, $(V + L)u = \beta u$ for any $V\in C(E)$. 

In the case of a noncompact state space, the two main conditions are the existence of two Lyapunov functions $g_1,g_2\in C(E,[0,\infty))$ similarly to Assumption \ref{cond:Lyapunov} (i) and with $\frac{g_1}{g_2}\to 0$ for $|y|\to\infty$ and for any two compactly supported probability measures $\nu_1,\nu_2$, there must exist constants $T,M > 0$ and measures $\rho_1,\rho_2\in\calP([0,T ])$ such that for all Borel sets $A\in\calB(E)$
\begin{align}\label{eq:mixingCond_FengKurtz}
    \int_0^T\int_E P(t,y,A)\diff\nu_1(y)\diff\rho_1(t)
    &\leq M \int_0^T\int_E P(t,y,A)\diff\nu_2(y)\diff\rho_2(t).
\end{align}

In this paper we provide an alternative control-theoretic perspective, where the abstract conditions needed for an LDP arise quite naturally from, and can be formulated in terms of, the dynamics of the underlying process. In comparison, the conditions used in \cite{BNS21} and inherited from the Feng-Kurtz approach, such as \eqref{eq:mixingCond_FengKurtz}, can be viewed as more opaque. Questions to address in future work include: whether there are more convenient conditions, to replace Assumption \ref{cond:nearMinimizer}, for the lower bound in Theorem \ref{thm:LDP}; to verify, or modify in suitable ways, the assumptions of Theorem \ref{thm:LDP} for other specific processes than the zig-zag process; extending the LDP to cover a larger class of PDMPs, e.g., removing the restriction on boundedness of the associated vector field.



\section{The zig-zag process}
\label{sec:zigzag}

Having established a general LDP for a class of PDMPs in Theorem \ref{thm:LDP}, we now focus on the zig-zag process and verify the corresponding assumptions. In Section \ref{sec:zigzag_def} we define the zig-zag process, and give assumptions under which the LDP upper bound holds, as well as the LDP lower bound in the one-dimensional case in Theorem \ref{thm:zigzagLDP}. The reason for why the arguments simplify in one dimension is that the set of admissible control intensities in one dimension forces finite rate measures to have convenient regularity properties. This is exploited in Section \ref{sec:zigzag_1drate} where we characterise the rate function in one dimension completely and discuss and compare our results with existing ones from \cite{BNS21} in Section \ref{sec:zigzag_existingResults}. The corresponding proofs are given in Section \ref{sec:proof_zigzag}. 


\subsection{Definition, assumptions and LDP}
\label{sec:zigzag_def}
The zig-zag process \cite{Bierkens17} is a position and velocity PDMP $Y_t=(X_t,V_t), t\geq 0$ on the state space $E=\R^d\times \{\pm 1\}^d$. The ODE is given through $\Psi(y)= (v,0)$, i.e. between events the position evolves linearly according to the constant velocity. For each component we have switching intensities for the $i$th component, $\l_i:E\to[0,\infty)$. The total switching intensity is the sum of these, $\l=\sum_{i=1}^d\l_i$ and the jump kernel for $y=(x,v)\in E$ with $\l(y)>0$ is given by
\begin{align*}
    Q(y,\diff y')
    &= \delta_x(\diff x')\sum_{i=1}^d\frac{\l_i(y)}{\l(y)}\delta_{F^iv}(\diff v'),
\end{align*}
with the flips $F^i:\{\pm1\}^d\to\{\pm1\}^d$ which switch $v_i$ to $-v_i$, i.e. 
\begin{align*}
    (F^iv)_j=\begin{cases}-v_j,&j=i\\ v_j,&\text{else}\end{cases}.
\end{align*}
This process is well suited to sampling from a given target stationary density $\pi(x)\propto\exp(-U(x))$ for a given potential function $U\in C^1(\R^d)$. Furthermore it is (exponentially) ergodic under suitable regularity and growth conditions on $U$ \cite{BRZ19}. In order to have $\pi\otimes\Unifpm$ as the invariant measure we need to choose the intensity $\l$ suitably. A sufficient condition to ensure $\pi\otimes\Unif(\{\pm1\}^d)$ is the stationary probability distribution is given by
$$\l_i(x,v)-\l_i(x,F^i v)=-v_i\frac{\partial\log\pi(x)}{\partial x^i}=v_i\partial_i U(x),$$
or equivalently we need to have a continuous excess switching intensity $\g:E\to[0,\infty)^d$ with $\g_i(x, F^i v)=\g_i(x,v)$ and 
\begin{align*}
    \l_i(x,v)=(v_i\partial_i U(x))_+ +\g_i(x,v).
\end{align*}
For $\g=0$ we call $\l_i,i=1,\dots,d$ the canonical switching intensities. In the notation of the previous sections we have
\begin{align*}
    B = B_d= \{1,\dots,d\},\quad
    \nu_0=\nu_d=\sum_{i=1}^d\delta_i,\quad
    \beta((x,v),i) = (x,F^i v),\quad
    \tilde\l(y,i)=\l_i(y).
\end{align*}

We make the following assumptions in order to obtain the LDP upper bound, which are the same assumptions used for exponential ergodicity in \cite{BRZ19}, as we will use the same Lyapunov function given there.

\begin{assumption}[Zig-zag process]\label{cond:zigzag}
$ $
\begin{enumerate}[(i)]
    \item $U\in C^2(\bR ^d)$ and for $\norm{x}\to\infty$ it holds
    \begin{align*}
        U&\to\infty,\quad \norm{\nabla U(x)}\to\infty,\quad
        \frac{\norm{\nabla U(x)}}{U(x)}\to0,\quad
        \frac{\norm{\Hess U(x)}}{\norm{\nabla U(x)}}\to0.
    \end{align*}
    \item $\gamma_i,i=1,\dots,d$ are continuous and bounded from above by $\bar\gamma\in[0,\infty)$.
\end{enumerate}
\end{assumption}

For the one-dimensional zig-zag process we make additionally the following assumptions in order to obtain the LDP lower bound. 

\begin{assumption}[One-dimensional zig-zag process]\label{cond:zigzag1D}
$ $
\begin{enumerate}[(i)]
    \item There is a $\underline\gamma>0$ such that $\underline\gamma\leq \g$.
    \item Outside a compact set $\log\l(\cdot,\pm1)$ are Lipschitz continuous. 
\end{enumerate}
\end{assumption}

Assumption \ref{cond:zigzag1D} is used for an approximation argument (see Lemma \ref{lem:smoothApprox}). Note that (i) excludes the case of the canonical switching intensities. The LDP upper bound is shown in Section \ref{sec:zigzagLDPUpper} and the LDP lower bound for the one-dimensional case in Section \ref{sec:zigzagLDPLower}.

\begin{theorem}\label{thm:zigzagLDP}
Let $\{ \eta _t \} _{t \geq 0}$ be the family of empirical measures of the zig-zag process. 
\begin{itemize}
\item[i)] Under Assumption \ref{cond:zigzag} the family $\{ \eta _t \} _{t \geq 0}$ satisfies the large deviation upper bound with rate function given by \eqref{eq:I}. 

\item[ii)] For $d=1$, under Assumptions \ref{cond:zigzag}--\ref{cond:zigzag1D}, the family of empirical measures of the zig-zag process also satisfies the matching large deviation lower bound, and therefore the full large deviation principle with rate function \eqref{eq:I}.
\end{itemize}
\end{theorem}

We briefly outline the proof. For the LDP upper bound for the multidimensional zig-zag process we need to verify Assumption \ref{cond:Lyapunov}. A suitable Lyapunov function is taken from \cite{BRZ19}, where exponential ergodicity of the zig-zag process is established.

For the LDP lower bound for the one-dimensional zig-zag process we need to verify Assumption \ref{cond:nearMinimizer}, i.e. the existence of a sufficiently regular near minimiser of $\eta\mapsto F(\eta)+\calI(\eta)$ and a corresponding near optimal control. As we see in Section \ref{sec:zigzag_1drate}, a finite rate function already forces considerable regularity (Proposition \ref{prop:ratezigzag_symmetry_diffable}) and we have an explicit optimal control (Proposition \ref{prop:OptimalControl}). Via an approximation argument (Lemma \ref{lem:smoothApprox}) by using the flux formulation (Proposition \ref{prop:fluxRate}) of the rate function we establish additionally that we can choose this near optimal control even continuous and positive which in turn establishes invariance (Lemma \ref{lem:invariance}) and irreducibility (Lemma \ref{lem:irreducibility}). These properties are however inherent to the one-dimensional case, such that the argument doesn't generalise to higher dimension.

\subsection{Characterisation of the rate function in one dimension}\label{sec:zigzag_1drate}
We show that the rate function for the one-dimensional zig-zag process forces finite rate measures to be symmetric and weakly differentiable (Proposition \ref{prop:ratezigzag_symmetry_diffable}), which leads to an explicit optimal control (Proposition \ref{prop:OptimalControl}) and an alternative flux representation (Proposition \ref{prop:fluxRate}). Finally, we rigorously show the formal limit in \cite{BNS21} for the optimal excess intensity as an implication of the equivalence of the Donsker-Varadhan form of the rate function and the control form (Proposition \ref{prop:ratefcnEquiv1D}).

Here, we do not assume Assumption \ref{cond:zigzag1D} to hold, but continue to assume Assumption \ref{cond:zigzag}.\\

As we only consider the one-dimensional case we drop the index in $\l_1$. We consider the feedback form of the rate function for the one-dimensional zig-zag process. Here 
\begin{align*}
    \calL f(y)=v\partial_x f(y)+\l(y)\big(f(x,-v)-f(x,v)\big)
\end{align*}
such that
\begin{align}\label{eq:ratezigzag}
    \calI(\eta)
    &= \inf_{\phi\in\calR_\eta}\int\ell\big(\phi(y), \l(y)\big)\diff \eta(y)
\end{align}
with
\begin{align*}
    \calR_\eta
    =\{\phi:&E\to[0,\infty) \text{ measurable}: \int \phi(y)\diff\eta(y)<\infty,\int\l(y)\diff\eta(y)<\infty\\
    &\int v\partial_x f(y)+\phi(y)\big(f(x,-v)-f(x,v)\big)\diff\eta(y)=0\text{ for all }f\in C_c^1(E) \}.
\end{align*}
We use the upper index $\pm$ whenever we consider a function or a measure where we fix $v=\pm1$. Proofs are given in Section \ref{sec:ratePropertiesZigZag}.

\begin{proposition}[Symmetry and weak differentiability]\label{prop:ratezigzag_symmetry_diffable}
Let $\eta\in\calP(E)$ with finite rate $\calI(\eta)<\infty$. Then the following hold:
\begin{enumerate}[(i)]
    \item $\eta^+=\eta^-$.
    \item $\eta$ is absolutely continuous w.r.t. $\lebesgue\otimes\Unifpm$, such that 
    \begin{align*}
        \eta(\diff y)=\rho(x)\diff x\otimes\Unifpm(\diff v),
    \end{align*}
    and the density $\rho$ is weakly differentiable with weak derivative 
    \begin{align}\label{eq:weakDerivative}
        \rho'=-\big(\phi^+-\phi^-\big)\rho\in L^1(\R),
    \end{align}
    where $\phi$ is an admissible control.
\end{enumerate}
\end{proposition}

Thus for a finite rate probability measure $\eta$ we have
\begin{align}\label{eq:etaWithFiniteRate}
    \eta(\diff y)=\rho(x)\diff x\otimes\Unifpm(\diff v)\quad\text{for }\rho\in W^{1,1}(\R).
\end{align}
Now, assume $\rho>0$ everywhere, such that we can write 
\begin{align}\label{eq:etaZigZagPositive}
    \rho(x)=\exp(-W(x))\in W^{1,1}(\R).
\end{align}
Then \eqref{eq:weakDerivative} becomes
\begin{align}\label{eq:derivativeW}
    W'
    &= \phi^+-\phi^-,
\end{align}
which, together with $\phi^+,\phi^-\geq0$ implies the form of an admissible controlled switching
intensity 
\[
\phi(x,v)=(vW'(x))_++\tilde\g(x),
\]
with $\tilde\g\geq0$. Using this we give an optimal control, i.e., an explicit minimiser of the control problem given by the rate function in \eqref{eq:ratezigzag}.

\begin{proposition}[Optimal control]
\label{prop:OptimalControl}
Let $\eta \in \calP (E)$ be such that $\calI (\eta) < \infty$. The optimal control $\phi^*\in\calR_\eta$, when \eqref{eq:etaZigZagPositive} holds,
is given by
\begin{align*}
    \phi^*(x,v)=(vW'(x))_++\frac12\big(\sqrt{4\l^+\l^-+(W')^2}-|W'|\big).
\end{align*}
If $\rho$ is not everywhere positive, i.e., let $\eta$ be as in \eqref{eq:etaWithFiniteRate} with 
\[
\rho=\exp(-W)\onebold\{\rho>0\},
\]
then an optimal control is given by $\phi^*$ on $\{\rho>0\}$ and $\l$ on $\{\rho=0\}$.
\end{proposition}

For an admissible control $\phi\in\calR_\eta$ for a given $\eta$ of the form \eqref{eq:etaWithFiniteRate}, define the corresponding \textit{fluxes}
\begin{align*}
    a(x) &= \rho (x) \phi ^+ (x), \\
    b(x) &= \rho (x) \phi ^{-} (x).
\end{align*}
With this definition, the balance equation \eqref{eq:weakDerivative} is $\rho ' = b - a.$ We can now express the large deviation rate function $\calI$ in terms of these fluxes.

\begin{proposition}[Flux formulation of the rate function]\label{prop:fluxRate}
Let $\eta$ be of the form \eqref{eq:etaWithFiniteRate} and $\l\in L^1(\eta)$. Let $ j_{\pm}:\R\times[0,\infty)^2\to[0,\infty]$ be defined by
\begin{align*}
    j_{\pm} (x,r,m) &= 
    \ell(m,r\lambda ^\pm(x)).
\end{align*}
Then,
\begin{align}
\label{eq:Iflux}
    \calI(\eta) &= \inf \left\{ \calJ (\rho, a, b): \ a,b \geq 0, a,b\in L^1(\R),\ b-a = \rho ' \right\},
\end{align}
with
\begin{align*}
\calJ (\rho, a, b) &= \frac{1}{2}\int_\R \left( j_+ (x, \rho(x), a(x)) + j_- (x, \rho(x), b(x)) \right) \diff x.
\end{align*}
Moreover, $j_{\pm}(x, \cdot, \cdot)$ is jointly convex in the last two arguments, lower semi-continuous on $[0,\infty) \times [0, \infty)$ and for $x$ such that $\lambda ^\pm (x) > 0$ continuous on $(0,\infty) \times [0, \infty)$.
\end{proposition}

In \cite{BNS21} it is established that, under certain assumptions, in one dimension the empirical measures of the zig-zag process satisfy an LDP with rate function in the Donsker-Varadhan form
\begin{align}\label{eq:DVrate}
    \calI _{DV} (\eta) = \sup _{u \in \calD_{++} (L)} \left\{ - \int _E \frac{L u}{u} \diff\eta \right\},
\end{align}
where $L$ and $\calD _{++} (L)$ denote the generator and associated class of positive test functions, respectively, used in Theorem 3.4 in \cite{BNS21}. 
The assumptions in \cite{BNS21} mostly coincide with our Assumption \ref{cond:zigzag}, apart from the additional Assumptions (C.1), (C.2), (C.3) therein (see \cite[Theorem 3.4]{BNS21}). These are tied to the existence of a second potential function which is used to find a second Lyapunov function and roughly behaves asymptotically for large $|x|$ in-between $U$ and $U'$. 
We emphasise that the results in \cite{BNS21} do not require a positive switching intensity for the LDP to hold. However, this additional requirement is needed to obtain an explicit expression of the rate function. To bridge the two results, in the following Proposition we show explicitly that the Donsker-Varadhan formulation \eqref{eq:DVrate} of the rate function indeed coincides with the control formulation \eqref{eq:ratezigzag} derived here. This makes the formal limit in Section 3 in \cite{BNS21} for the rate function for the canonical switching intensity rigorous.

\begin{proposition}[Equivalence of rate functions and canonical switching intensity]
\label{prop:ratefcnEquiv1D}
Assume additionally that $U \in C^3 (\bR)$ and that there exists an auxiliary potential satisfying conditions (C.1)--(C.3) of \cite[Theorem 3.4]{BNS21}. 
Then the control-form \eqref{eq:ratezigzag} of the rate function coincides with the Donsker-Varadhan form \eqref{eq:DVrate}. Thus, the LDP holds with the explicitly given rate function via Proposition \ref{prop:OptimalControl}.
In particular, for $\g\equiv0$ and $\eta$ of the form \eqref{eq:etaWithFiniteRate} the rate function becomes
\begin{align}\label{eq:rate_zigzag_canonical}
    \calI(\eta)
    &= \begin{cases}
    \frac{1}{2}\int_\R\Big(|W'|\big(\log\frac{W'}{U'}-1\big) +|U'|\Big)\exp(-W)\diff x,&\text{if }\sign(W')=\sign(U'),
    \\
    \infty,&\text{otherwise.}
    \end{cases}
\end{align}
Here we take $\sign(W') = \sign(U')$ to mean that $W' = 0$ on $\{ U' = 0\}$.
\end{proposition}

\subsection{Discussion}
\label{sec:zigzag_existingResults}
Let us briefly recap the results in \cite{BNS21} on the one-dimensional zig-zag process. The abstract conditions in \cite{BNS21}, see Section \ref{sec:LDPabstract_discussion}, are verified for the one-dimensional zig-zag process with Donsker-Varadhan rate function \eqref{eq:DVrate}. Furthermore, an explicit form of the rate function on the torus for a positive excess intensity and for sufficiently regular measures is given and it is shown that it is monotonically decreasing in the excess switching intensity $\g$. With this the limit \eqref{eq:rate_zigzag_canonical} is formally given.

We give an alternative proof of the LDP for the empirical measure of the one-dimensional zig-zag process based on the control theoretic viewpoint, thus showcasing how one may verify the given conditions for the abstract LDP. We give an optimal control for the rate function, which in turn allows us to evaluate the rate function on the whole domain of finiteness in $\R$. Moreover, combining the results of the LDP in \cite{BNS21} and Proposition \ref{prop:ratefcnEquiv1D}, we can make the formal limit for canonical switching intensities \eqref{eq:rate_zigzag_canonical} rigorous. For the last part of the canonical switching intensities we need the result in \cite{BNS21} as our argument for the LDP lower bound relies on a smoothing approximation argument in Lemma \ref{lem:smoothApprox}, but the condition $\sign(U')=\sign(W')$ for finite rate measures is violated after mollification, thus leading to an infinite rate.

For the multidimensional zig-zag process we show the LDP upper bound with a rate function in control form, which is not considered in \cite{BNS21}. However, the full LDP here is considerably harder, as the way we went about proving the lower bound for the one-dimensional case relies on some favorable properties which do not survive in higher dimensions, such as the regularity of finite rate measures and the knowledge of the explicit rate function.

\section{Proof of the abstract LDP theorem}
\label{sec:proof_abstract}
The proof of Theorem \ref{thm:LDP}, the abstract large deviation result for position-velocity PDMPs, is split into establishing a variational representation of exponential integrals of the form $-\frac1 T\log\bE\exp[-TF(\eta_T)]$ in Section \ref{sec:representation}, examining the rate function and its properties in Section \ref{sec:rateProperties}, the proof of the Laplace upper bound in Section \ref{sec:proofLDPUpper} and lastly the proof of the Laplace lower bound in Section \ref{sec:proofLDPLower}.


\subsection{Variational representation}
\label{sec:representation}
The first step in the weak convergence approach is to establish a variational representation of $-\frac1 T\log\bE\exp[-TF(\eta_T)]$ for an arbitrary bounded, measurable $F$, which is the aim of this subsection. This is done by first recalling a variational representation for PRMs, given in Theorem \ref{thm:representationPRM}. From this general representation, we show the representation formula for $\eta_T$, as stated in Proposition \ref{prop:representation}. We begin by introducing some notation for the PRM framework.

Let $\calG_T$ be the augmentation of $\sigma\{N((0,s]\times A):s\in[0,T],A\in\calB(B\times[0,\infty))\}$ with $\bP$-null sets in $\calB(\M)$ and let $\calP\calF$ be the predictable $\sigma$-field on $[0,\infty)\times\M$ with the filtration $\{\calG_t\}_{t\in[0,\infty)}$ on $(\M,\calB(\M))$. Let
\begin{align*}
    \calA_\infty 
    &= \{\tilde\phi:\M\times [0,\infty)\times B\to[0,\infty), \calP\calF\otimes\calB(B)\text{-}\calB[0,\infty)\text{ measurable}\},\\
    \calA_{\infty,b}
    &= \{\tilde\phi\in\calA_\infty: \forall T\in[0,\infty)\ \exists n\in\N\text{ with }\frac1n\leq\tilde\phi\leq n\},\\
    \calA_{\infty,b*}
    &= \{\tilde\phi\in\calA_\infty: \forall T\in[0,\infty)\ \exists n\in\N\text{ with }\int_0^T\int_B\tilde\phi(t,b)\diff\nu_0(b)\diff t\leq n\}.
\end{align*}
We will sometimes write the time dependency for $\tilde\phi\in\calA_\infty$ as an index and usually suppress the dependency on $\M$ in the notation. Let $\calA_T, \calA_{T,b},\calA_{T,b*}$ be the corresponding restrictions to $[0,T]$.

In this section we consider also the smaller space $\hat\M=\calM_{\FC}([0,\infty)\times B)$ and the larger space $\bar\M=\calM_{\FC}([0,\infty)\times B\times [0,\infty)^2)$. Correspondingly let $\bar\bP$ be the probability measure such that $\bar N:\bar\M\to\bar\M, \bar N(m)=m$ is a PRM with intensity $\lebesgue\otimes \nu_0\otimes\lebesgue\otimes\lebesgue$. Let $\bar\calA_\infty,\bar\calA_{T},\bar\calA_{T,b},\bar\calA_{T,b*}$ be the corresponding straightforward adaptations.

We consider a controlled PRM with $\tilde\phi\in\calA_{\infty,b*}$ selecting the intensity by thinning,
\begin{align}\label{eq:N_lambda}
    N^{\tilde\phi}([0,t]\times A)
    &= \int_0^t\int_A\int_0^\infty\onebold_{[0,\tilde\phi(s,b)]}(u) N(\diff s,\diff b,\diff u)
\end{align}
such that we can consider $N^{\tilde\phi}=G_{\tilde\phi}(N)$ for a measurable function $G_{\tilde\phi}:\M\to\hat\M$.

We also define the compensated controlled PRM 
\begin{align}\label{eq:N_compensated}
    N_c^{\tilde\phi}(\diff t,\diff b)=N^{\tilde\phi}(\diff t,\diff b)-\tilde\phi(t,b)\diff\nu_0(b)\diff t.
\end{align}
Now take $\phi\in\bar\calA_{\infty,b*}$. Analogously, let $\bar N^\phi\in\M$ be defined as
\begin{align*}
    \bar N^\phi((0,t_1]\times A\times(0,t_2])
    &= \int_0^{t_1}\int_A\int_0^{t_2}\int_0^\infty\onebold_{[0,\phi(s,b,u)]}(r)\bar N(\diff s,\diff b,\diff u, \diff r),
\end{align*}
and for $\phi\equiv 1$ we write $\bar N^1$. Then, under $\bP$, $N$ has the same distribution as $\bar N^1$ under $\bar\bP$. Note the absence of a tilde for an intensity as in $\phi\in\bar\calA_\infty$ as a notational exception for this subsection.

The representation of exponential integrals of $\eta_T$ is based on the following variational representation for PRMs obtained in Theorem 8.12 in \cite{BD19}. Consider for notational convenience the PRMs as processes defined on the time interval $[0,T]$ instead of $[0,\infty)$.

\begin{theorem}[Theorem 8.12 in \cite{BD19}]
\label{thm:representationPRM}

Let $F:\M_{|[0,T]}\to\R$ be measurable and bounded. Then
\begin{align*}
    -\log\bE[\exp\{-F(N)\}]
    &= -\log\bar\bE[\exp\{-F(\bar N^1)\}]\\
    &=\inf_{\phi\in\bar\calA_{T,b}}\bar\bE\Big[ F(\bar N^\phi)+\int_0^T\int_{B}\int_{[0,\infty)}\ell(\phi(t,b,u))\diff u\diff \nu_0(b)\diff t\Big].
\end{align*}
\end{theorem}

We use this for a representation for the random measure $N^{\tilde\l}$. With $\tilde\l\in\calA_{\infty,b*}$ we denote the predictable intensity given by  $\tilde\l(\tilde Y_{t-},b)$ with a slight abuse of notation. 

\begin{corollary}
\label{cor:representation_predPRM}
Let $F:\hat\M_{|[0,T]}\to\R$ be measurable and bounded. Then,
\begin{align*}
    -\log\bE[\exp\{-F(N^{\tilde\l})\}] 
    &= \inf_{\tilde\phi\in\calA_{T,b*}}\bE \Big[F(N^{\tilde\phi}) + \int_0^T\int_B\ell(\tilde\phi_t(b),\tilde\l_t(b))\diff\nu_0(b)\diff t\Big].
\end{align*}
\end{corollary}
\begin{proof}
Applying Theorem \ref{thm:representationPRM} to the measurable and bounded function $F\circ G_{\tilde\l}$ gives
\begin{align*}
    &-\log\bE[\exp\{-F(N^{\tilde\l})\}] \\
    &\quad= -\log\bar\bE[\exp\{-F(G_{\tilde\l}(\bar N^1))\}]\\ 
    &\quad= \inf_{\phi\in\bar\calA_{T,b}}\bar\bE\ \left[ F(G_{\tilde\l}(\bar N^\phi)) + \int_0^T\int_0^\infty\int_B\ell(\phi(t,b,u))\diff\nu_0(b)\diff u\diff t\right].
\end{align*}
Because
\begin{align*}
    G_{\tilde\l}(\bar N^\phi)([0,t]\times A)
    &= \int_0^t\int_A\int_0^\infty\int_0^\infty\onebold_{[0,\tilde\l(s,b)]}(u)\onebold_{[0,\phi(s,b,u)]}(r)\diff\bar N(s,b,r,u),
\end{align*}
it holds that, under $\bar\bP$, $G_{\tilde\l}(\bar N^\phi)$ is distributed as $N^{\tilde\phi}$ under $\bP$ where
\begin{align*}
    \tilde\phi(t,b)
    &= \int_0^{\tilde\l(t,b)}\phi(t,b,u)\diff u.
\end{align*}
If $\tilde\l(t,b)=0$ then so is $\tilde\phi(t,b)$. For $\tilde\l(t,b)>0$ we have by Jensen's inequality that
\begin{align*}
    \int_0^{\tilde\l(t,b)}\ell(\phi(t,b,u))\diff u
    &\geq \tilde\l(t,b)\ell\Bigg(\int_0^{\tilde\l(t,b)}\frac{1}{\tilde\l(t,b)}\phi(t,b,u)\diff u\Bigg)\\
    &= \tilde\l(t,b)\ell\Bigg(\frac{\tilde\phi(t,b)}{\tilde\l(t,b)}\Bigg)\\
    &= \ell(\tilde\phi(t,b),\tilde\l(t,b))
\end{align*}
such that $\phi(t,b,\cdot)$ is optimal if it is constant $\tilde\phi(t,b)$ on $[0,\tilde\l(t,b)]$, and $1$ on $(\tilde\l(t,b),\infty)$ such that we can restrict the infimum to $\tilde\phi\in\calA_{T}$. Now note that as $\phi\leq n$ for sufficiently large $n\in\N$, we have 
\begin{align*}
    \int_0^T\int_B\tilde\phi(t,b)\diff\nu_0(b)\diff t
    &\leq \int_0^T\int_B n\tilde\l(t,b)\diff\nu_0(b)\diff t\\
    &\leq \int_0^T n\l_t\diff t <\infty
\end{align*}
for all $T\in[0,\infty)$ as $\l_t$ is integrable on finite time intervals. Thus, we can further restrict the infimum to $\tilde\phi\in\calA_{T,b*}$.
\end{proof}

From Theorem \ref{thm:representationPRM} we obtain a representation for the empirical measures of the type of PDMPs considered here (see Section \ref{sec:PDMP}). For a given control $\tilde\phi\in\calA_{T,b*}$, we write $\bar Y$ for the controlled PDMP, defined by 
\begin{align}
\label{eq:PRMSDE_phi}
    \bar Y_t 
    &= \bar Y _0 + \int _0 ^t \Psi (\bar Y _{s-})\diff s + \int _{[0,t]\times B } \left( \beta(\bar Y_{s-}, b)- \bar Y_{s-} \right) N^{\tilde\phi}(\diff s,\diff b).
\end{align}
Moreover, we take $\bar\eta_T=\frac1T\int\delta_{\bar Y_t}\diff t$ to denote the corresponding controlled empirical measure. For a given PRM $N$, and an intensity $\tilde\phi\in\calA_{\infty,b*}$, the controlled PRM $N^{\tilde\phi}$ has a.s. finitely many atoms on finite time intervals and in between jumps $Y$ evolves according to $\Psi$. The latter admits a global flow by Assumption \ref{cond:PDMPStandardAssumptions}. Therefore, there exists a unique strong, non-explosive c\'adl\'ag solution $\tilde Y = \{ \tilde Y _t \}_{t \geq 0}$, which depends measurably on $N$, to the controlled SDE.


\begin{proposition}[Representation for empirical measures of PDMP]\label{prop:representation}
For measurable and bounded function $F:\calP(E)\to\R$ it holds
\begin{align*}
    &-\frac1 T\log\bE[\exp\{-TF(\eta_T)\}] \\
    &\quad=\inf_{\tilde\phi\in\calA_{T,b*}}\bE \Big[F(\bar\eta_T) + \frac1 T\int_0^T\int_B\ell\big(\tilde\phi_t(b),\tilde\l(\bar Y_{t-},b)\big)\diff\nu_0(b)\diff t\Big].
\end{align*} 
\end{proposition}
\begin{proof}
We can consider $Y$ in \eqref{eq:PRMSDE_phi} for the intensity $\tilde\l$ as a measurable function $f$ of $N_{\tilde\l}\in\hat\M_{|[0,T]}$, and $\eta_T=\hat f(Y)=\frac1T\int\delta_{Y_t}\diff t$. 
Now use Corollary \ref{cor:representation_predPRM} for the bounded and measurable composition $F\circ \hat f\circ f$.
\end{proof}

\subsection{Properties of the rate function}
\label{sec:rateProperties}

In this section we show that the rate function \eqref{eq:I} can be expressed in the feedback-control form given in \eqref{eq:rateFeedback} (Lemma \ref{lem:feedbackControl}), is convex (Lemma \ref{lem:convexity}), and has compact sublevel sets (Lemma \ref{lem:compactLevelSets}). For the proofs, recall from Sections \ref{sec:notation} and \ref{sec:assumptions} that $\calH (\cdot \parallel \nu _0)$, defined in \eqref{eq:D}, is convex and has compact sublevel sets, $C(y,\nu)$ defined in \eqref{eq:C} is convex in $\nu$ and lower semicontinuous, and $g$ defined in \eqref{eq:g}, is continuous. Let $h:\calM(B)\to[0,\infty]$ be defined by
\begin{align}\label{eq:h}
    h(\nu)&= \re(\nu_{|{B_c}}\parallel{\nu_c}_{|{B_c}}) + \nu(B).
\end{align}
This function is then convex and has compact sublevel sets.

\begin{lemma}[Feedback control]\label{lem:feedbackControl}
The rate function $\calI$ defined in \eqref{eq:I} agrees with the feedback-control form \eqref{eq:rateFeedback}.
\end{lemma}
\begin{proof}
Let $\tilde\calI$ be the rate function in feedback control form \eqref{eq:rateFeedback}. We want to show $\tilde\calI=\calI$. Let $\ve>0$.

We start by showing $\tilde\calI\leq\calI$. Take $\eta$ with $\calI(\eta)<\infty$. Then there is a $\mu\in\calS_\eta$ with
\begin{align*}
    \int C(y,\nu)\diff\mu(y,\nu)\leq \calI(\eta)+\ve
\end{align*}
Let  $(\bar Y,\nu)\sim\mu$ and define the feedback control intensity $u:E\to\calM(B), y\mapsto u_y=\bE(\nu|\bar Y=y)$. By Jensen's inequality we have
\begin{align*}
    \int C(y,u_y) \diff\eta(y)
    &= \int C(y,u_y)\diff [\mu]_1(y)
    \leq \int C(y,\nu) \diff \mu(y,\nu)
\end{align*}
and
\begin{align*}
    \int(\calL^{u_y}f)(y)\diff\eta(y)
    &= \int\Big[ \langle \Psi (y), \grad f(y) \rangle + \int _B \left( f(\beta(y,b)) - f(y) \right) \diff u_y(b)\Big]\diff\eta(y)\\
    &=\int (\calL^\nu f)(y)\diff\mu(y,\nu)=0
\end{align*}
for all $f\in C_c^1(E)$, as well as 
\begin{align*}
    \int h(u_y) \diff\eta(y)
    = \int h(u_y)\diff [\mu]_1(y)
    \leq \int h(\nu) \diff [\mu]_2(\nu)<\infty,
\end{align*}
such that $u_y\ll\nu_0$ $\eta$-a.s.. Now define the feedback control intensity as 
\begin{align*}
    \tilde\phi(y,b)
    &= \begin{cases}
        \frac{\diff u_y}{\diff\nu_0},(b),&\text{if }u_y\ll\nu_0\\
        0,&\text{else.}
    \end{cases}.
\end{align*}
Then $\tilde\phi\in\calR_\eta$ with $\int\int\ell(\tilde\phi(y,b),\tilde\l(y,b))\diff\nu_0(b)\diff\eta(y)\leq\calI(\eta)+\ve$.

Next, we show the reverse inequality $\tilde\calI\geq\calI$. Consider $\eta$ with $\tilde \calI(\eta)<\infty$. Then there is a $\tilde\phi\in\calR_\eta$ with
\begin{align*}
    \int\int\ell\big(\tilde\phi(y,b), \tilde\l(y,b)\big)\diff\nu_0(b) \diff \eta(y)
    \leq \tilde \calI(\eta)+\ve.
\end{align*}
Let $\mu(L\times M)=\int_L\delta_{\tilde\phi(y,\cdot)\nu_0}(M)\diff\eta(y)$ for $M\in\calB(E),L\in\calB(\calM(B))$. Then
\begin{align*}
    \int C(y,\nu)\diff \mu(y,\nu) 
    &= \int\int\ell\big(\tilde\phi(y,b), \tilde\l(y,b)\big)\diff\nu_0(b) \diff\eta(y)
    <\infty
\end{align*}
and
\begin{align*}
    \int\phi(y)\diff\eta(y) + \int\int_{B_c}\ell(\tilde\phi(y,b))\diff\nu_0(b)\diff\eta(y)
    &=\int h(\tilde\phi(y,\cdot)\nu_0) \diff\eta(y)\\
    &= \int h(\nu) \diff[\mu]_2(\nu)<\infty.
\end{align*}
Furthermore,
\begin{align*}
    \int (\calL^\nu f)(y)\diff\mu(y,\nu)
    &= \int\Big[ \langle \Psi (y), \grad f(y) \rangle + \int _B \left( f(\beta(y,b)) - f(y) \right) \diff \nu(b)\Big]\diff\mu(y,\nu)\\
    &=\int(\calL^{\tilde\phi(y,\cdot)}f)(y)\diff\eta(y),
\end{align*}
which vanishes for all $f\in C_c^1(E)$. Then $\mu\in\calS_\eta$ with $\int C(y,\nu)\diff\mu(y,\nu)\leq\tilde\calI(\eta)+\ve$.
\end{proof}

\begin{lemma}[Convexity]\label{lem:convexity}
The rate function $\calI$ defined in \eqref{eq:I} is convex.
\end{lemma}
\begin{proof}
Let $\eta_1,\eta_2\in\calP(E)$ both with finite rate and $\l_1,\l_2\in(0,1)$ with $\l_1+\l_2=1$. Let $\ve>0$ be arbitrary. There are $\mu_i\in\calS_{\eta_i}$ with 
\begin{align*}
    \int C(y,\nu)\diff\mu_i(y,\nu)\leq\calI(\eta_i)+\ve,\quad i=1,2.
\end{align*}
Let $\mu=\l_1\mu_1+\l_2\mu_2$ and $\eta=[\mu]_1=\l_1\eta_1+\l_2\eta_2$. Then $\mu\in\calS_\eta$ and we have
\begin{align*}
    \calI(\eta)
    &\leq \int C(y,\nu)\diff\mu(y,\nu)
    \leq \l_1\calI(\eta_1) +  \l_2\calI(\eta_2) + 2\ve.\qedhere
\end{align*}
\end{proof}

To prove that $\calI$ has compact sublevel sets, and later also to prove Lemma \ref{lem:tightness}, we make use of the following standard inequalities: for every $\kappa>1$ there are constants $c_1,c_2,c_3$ such that, for all $\phi,\l\in[0,\infty)$,
\begin{align}
\begin{split}
\label{eq:ell_inequalities}
    \phi\log\phi
    &\leq c_1\ell(\phi,\l)+ c_2 \l^\kappa+ c_3, \\
    \phi  &\leq\ell(\phi,\l)+c\l.
    \end{split}
\end{align}
Moreover, we use the following result for lower-semicontinuous functions, which can be found in for example \cite{Dupuis97}.
\begin{lemma}[Theorem A3.12 in \cite{Dupuis97}]
\label{lem:lsc}
Let $C$ be bounded from below and lower semicontinuous on a Polish space and let $\mu_n\implies\mu$. Then, 
\begin{align*}
    \liminf_{n\to\infty}\int C\diff\mu_n\geq\int C\diff\mu.
\end{align*}
\end{lemma}

\begin{lemma}[Compact sublevel sets]\label{lem:compactLevelSets}
The rate function $\calI$ defined in \eqref{eq:I} has compact sublevel sets.
\end{lemma}
\begin{proof}
We first show that $\calI$ has tight sublevel sets. If $E$ is compact, then this holds trivially. Otherwise, on a noncompact state space for a position velocity PDMP, since $V$ need not belong to $C_c^1(E)$, we approximate it by a sequence of functions $V_n\in C_c^1(E)$. Let $\a_n:[0,\infty)\to[0,\infty)$ be a smooth and concave function, with $\a_n(x)=x$ on $[0,n]$ and $\a_n(x)=2n$ on $[3n,\infty)$. Then $\a_n'\in[0,1]$. Consider also $r_n:E\to[0,1]$ and let it just depend on the norm of the position $\norm{x}$ for $y=(x,v)$, with $r_n(y)=1$ for $\norm{x}\leq n$, $r_n(y)=0$ for $\norm{x}> n+2$ and $\norm{\nabla r_n(y)}\in[0,1]$. Let 
\begin{align*}
    V_n(y)=\a_n(V(y))\cdot r_n(y)\in C_c^1(E).
\end{align*}
By assumption $r_n(y)=r_n(\beta(y,b))$ for all $y,b$. Then, using concavity of $\a_n$,
\begin{align*}
    \calL^{\nu} V_n(y)
    =& \inner{\Psi(y)}{\nabla V_n(y)} + \int V_n(\beta(y,b))-V_n(y)\diff\nu(b)\\
    \leq& \a_n'(V(y))r_n(y)\inner{\Psi(y)}{\nabla V(y)} + \a_n(V(y))\inner{\Psi(y)}{\nabla r_n(y)} + \\
    &r_n(y) \int \a_n'(V(y))\Big(V(\beta(y,b))-V(y)\Big)\diff\nu(b)\\
    =& \a_n'(V(y))r_n(y) \calL^{\nu}V(y) + \a_n(V(y))\inner{\Psi(y)}{\nabla r_n(y)}.
\end{align*}
We have
\begin{align*}
    &-\calL^\nu V_n(y)+C(y,\nu) + |\a_n(V(y))\inner{\Psi(y)}{\nabla r_n(y)}| \\
    & \qquad \geq\min\{-\calL^\nu V(y),0\} - \a_n(V(y))\inner{\Psi(y)}{\nabla r_n(y)} + C(y,\nu) \\
    & \qquad \qquad + |\a_n(V(y))\inner{\Psi(y)}{\nabla r_n(y)}|\\
    &\qquad \geq\min\{g(y),C(y,\nu)\}
\end{align*}
which is bounded from below due to $g$ being continuous and having compact sublevel sets. Also, for all $y$ and $\nu$, we have $\calL^\nu V_n(y)\to\calL^\nu V(y)$ for $n\to\infty$, where the convergence of the jump part holds by applying monotone convergence to both $\int V_n(\b(y,b))\diff\nu(b)$ and $\int V_n(y)\diff\nu(b)$.

Now take $\eta\in \calP (E)$ such that $\calI (\eta) \leq M$. Then there is a measure $\mu\in\calS_\eta$ with $\int C(y,\nu)\diff\mu(y,\nu)\leq M+\ve$. Then,
\begin{align*}
    \int g(y)\diff\eta(y)
    &\leq\int-\calL^\nu V(y) + C(y,\nu)\diff\mu(y,\nu)\\
    &= \int\liminf_{n\to\infty}-\calL^\nu V_n(y) + C(y,\nu)\diff\mu(y,\nu)\\
    &\leq \int\liminf_{n\to\infty}\Big[-\calL^\nu V_n(y) + C(y,\nu) + |\a_n(V(y))\inner{\Psi(y)}{\nabla r_n(y)}|\Big]\diff\mu(y,\nu)\\
    &\leq\liminf_{n\to\infty} \int-\calL^\nu V_n(y) + C(y,\nu) + |\a_n(V(y))\inner{\Psi(y)}{\nabla r_n(y)}|\diff\mu(y,\nu)\\
    &\leq M+\ve + \liminf_{n\to\infty}\int\underbrace{|\a_n(V(y))|}_{\leq 2n}\underbrace{|\inner{\Psi(y)}{\nabla r_n(y)}|}_{\leq c\onebold\{\norm{x}\in [n,n+2]\}}\diff\mu(y,\nu)\\
    &\leq M + \ve +2c\liminf_{n\to\infty}n\eta(\norm{x}\in [n,n+2])\\
    &= M+\ve.
\end{align*}
This implies the claimed tightness; see Lemma \ref{lem:tightness}.

It remains to show lower semicontinuity. Let $\eta_n\implies\eta$ with $\liminf_{n\to\infty}\calI(\eta_n)<\infty$. W.l.o.g.\ we can take $R=\sup_{n\in\N}\calI(\eta_n)<\infty$ and $\lim_{n\to\infty}\calI(\eta_n)=\liminf_{n\to\infty}\calI(\eta_n)$. Let $\mu_n\in\calS_{\eta_n}$ with $$\int C(y,\nu)\diff\mu_n(y,\nu)\leq\calI(\eta_n)+\frac1 n\leq R+1.$$
We now show that $\{\mu_n:n\in\N\}$ is tight. From $\eta_n\implies\eta$ it holds that the collection $\{[\mu_n]_1:n\in\N\}=\{\eta_n:n\in\N\}$ is tight. 
Also, 
\[
\sup_{n\in\N}\int g(y)\diff[\mu_n]_1(y)<\infty,
\]
by the above. Therefore, with 
\[
\sup_{n\in\N}\int C(y,\nu)\diff\mu_n(y,\nu)<\infty,
\]
this gives us (recall \eqref{eq:ell_inequalities} and \eqref{cond:Lyapunov}),
\begin{align*}
    \int \l(y)\diff[\mu_n]_1(y)
    &\leq c_1\int g(y)\diff[\mu_n]_1(y)+c_2,\\
    \int\int_{B_c}\tilde\l(y,b)^\kappa\diff\nu_c(b)\diff[\mu_n]_1(y)
    &\leq c_1\int g(y)\diff[\mu_n]_1(y)+c_2,\\
    \int \nu(B)\diff[\mu_n]_2(\nu)
    &\leq 
    \int \ell\Big(\nu(B),\l(y)\Big) + c\l(y)\diff\mu_n(y,\nu),\\
    \int\re(\nu_{|B_c}\parallel{\nu_c}_{|B_c})\diff[\mu_n]_2(\nu)
    &\leq c_1\int \Big[ C(y,\nu) + c_2\int\tilde\l(y)^\kappa\diff\nu_c(b)\Big]\diff\mu_n(y,\nu).
\end{align*}
For each of the four inequalities, the supremum over $n\in\N$ on the left-hand side is finite. By the last two inequalities we also obtain
\[
\sup_{n\in\N}\int h(\nu)\diff[\mu_n]_2(\nu)<\infty,
\]
and thus $\{[\mu_n]_2\}$ is tight. Take a subsequence $\mu_n\implies\mu$ with $[\mu]_1=\eta$. Then $\mu\in\calS_\eta$, as the integrability conditions for $\mu$ in the definition of $\calS_\eta$ hold by the above and Lemma \ref{lem:lsc}, and for $f\in C_c^1(E)$, using the same argument as in the proof of Lemma \ref{lem:convergenceJumpPart}, we have
\begin{align*}
    \int(\calL^\nu f)(y)\diff\mu(y,\nu)
    &= \lim_{n\to\infty} \int(\calL^\nu f)(y)\diff\mu_n(y,\nu)
    =0.
\end{align*}
Thus,
\begin{align*}
    \liminf_{n\to\infty}\calI(\eta_n)
    &\geq\liminf_{n\to\infty} \int C(y,\nu)\diff\mu_n(y,\nu)
    \geq\int C(y,\nu)\diff\mu(y,\nu)
    \geq \calI(\eta),
\end{align*}
which establishes lower semicontinuity. This completes the proof.
\end{proof}

\subsection{Laplace principle upper bound}\label{sec:proofLDPUpper}
In this section we prove the Laplace upper bound \eqref{eq:LDPUpper}.
\begin{proposition}
\label{prop:LaplaceUpper}
Let $\{\eta _T\} _{T \geq 0}$ be the sequence of empirical measures associated with the Markov process $Y$. Take $F \in C_b (\calP (E))$ and define $\calI$ as in \eqref{eq:I}. Under Assumptions \ref{cond:statespace}, \ref{cond:PDMPStandardAssumptions}, \ref{cond:markspace}, \ref{cond:wellposed} and \ref{cond:Lyapunov}, we have the Laplace upper bound
\begin{align*}
    \liminf _{T \to \infty} - \frac{1}{T} \log \bE \left[ e ^{-T F (\eta _T)}\right] \geq \inf _{\eta \in \calP (E)} \{ F(\eta) + \calI (\eta) \}. 
\end{align*}
\end{proposition}

For the remainder of this section, we take an increasing sequence $\{ t_n \} _{n \geq 1}$, such that $t_n\to\infty$ and
\begin{align}
    \lim _{n \to \infty} - \frac{1}{t_n} \log \bE \left[ e^{-t_n F(\eta _{t_n})} \right] = \liminf _{T \to \infty} - \frac{1}{T} \log \bE \left[ e ^{-T F (\eta _T)}\right].
\end{align}
For each $n \geq 1$, let $\tilde\phi^n\in\calA_{t_n,b*}$ be an $\ve^n=\frac1 n$-optimal control in the variational representation Proposition \ref{prop:representation}, and let $\bar Y_t^n$ be the controlled PDMP with intensity $\tilde\phi^n$; for notational convenience we drop the index $n$ for most of the calculations. We also take $\mu _n$ to denote the empirical measure on $E\times\calM(B)$ defined by
\begin{align*}
    \mu_n
    &= \frac{1}{t_n}\int_0^{t_n} \delta_{(\bar Y_{s-}^n,\tilde\phi_{s}^n\nu_0)}\diff s.
\end{align*}
This $\mu _n$ keeps track of both the state and the applied controls, averaged over time. Proposition \ref{prop:LaplaceUpper} is proved by showing tightness of the $\mu _n$s and then characterising the possible limiting measures. In Lemma \ref{lem:tightness} we show the tightness by treating the two marginals separately and using the Lyapunov function $V$ from Assumption \ref{cond:Lyapunov}. Lemma \ref{lem:tightness} also gives some basic inequalities for any limiting measure $\mu$. Next, in Lemmas \ref{lem:convergenceJumpPart}-\ref{lem:integralLnu} we further characterise the limiting measure. In particular, we verify the stationarity constraint and thus that $\mu$ indeed belongs to $\calS _{[\mu] _1}$. For this, in Lemma \ref{lem:convergenceJumpPart} we show that the unbounded jump terms converge to 0. This is then used in Lemma \ref{lem:integralLnu} to establish the stationarity constraint. Combined with the bounds obtained in Lemma \ref{lem:tightness}, this shows that $\mu \in \calS _{[\mu]_1}$.  

Due to the boundedness of $F$ we have bounded running costs,
\begin{align}\label{eq:boundedRunningCosts}
    \bE\left[ \frac1 T\int_0^T\int\ell\big(\tilde\phi(t,b),\tilde\l(\bar Y_{t-},b)\big)\diff\nu_0(b)\diff t \right]
    &= \bE \left[\int C(y,\nu)\diff\mu_n(y,\nu) \right]\\
    &\leq 2\norm{F}_\infty+1, \nonumber
\end{align}
for all $T \geq 0$. By Jensen's inequality we also have 
\begin{align*}
    \bE \left[\frac1 T\int_0^T\ell\big(\phi_t,\l(\bar Y_{t-})\big)\diff t \right] \leq 2\norm{F}_\infty+1.
\end{align*}
for all $T \geq 0$. In particular, using \eqref{eq:ell_inequalities}, this implies
\begin{align}
\label{eq:bdd_expected_intensity}
\bE\left[ \int_{[0,T]}\int_{B}\tilde\phi(s,b)\diff\nu_0(b)\diff s \right] = \bE\left[\int_{[0,T]}\phi(s)\diff s\right]<\infty
\end{align}
for all $T \geq 0$. The bounded running costs together with the existence of a Lyapunov function give us tightness of $\mu_n$ in the following lemma. Thus, we can fix a weakly converging subsequence $\mu_n\implies\mu$, for some $\mu \in \calP (E \times \calM (B))$. According to the Skorokhod representation theorem there is a probability space $(\bar\Omega,\bar\calF,\bar\bP)$ and random elements $\bar\mu_n,n\in\N,$ and $\bar\mu$ on it, such that $\bar\mu_n\sim\mu_n,\bar\mu\sim\mu$ and $\bar\bP$-a.s. $\bar\mu_n\implies\bar\mu$ for $n\to\infty$. We will abuse notation a bit, and not invoke this in our notation. 

\begin{lemma}
\label{lem:tightness}
The family $\{\mu_n:n\in\N\}$ is tight. Moreover, 
\begin{align*}
    \sup_{n\in\N}\bE \left[\int g(y)\diff[\mu_n]_1(y)\right]
    &<\infty,\\
    \sup_{n\in\N}\bE\left[\int\nu(B)\diff[\mu_n]_2(\nu)\right]
    &<\infty,\\
    \sup_{n\in\N}\bE\left[ \int h(\nu)\diff[\mu_n]_2(\nu)\right]
    &<\infty,
\end{align*}
and for every compact set $K\subset E$
\begin{align*}
    \sup_{n\in\N}\bE\int\onebold\{y\in K\}\re(\nu\parallel\nu_0)\diff\mu_n(y,\nu)<\infty.
\end{align*}
Tightness implies that $\mu_n\implies\mu$ along a subsequence, again denoted by $n$, for some $\mu$.
Similar to the above, for this limiting measure $\mu$ we have
\begin{align*}
    \bE \left[\int g(y)\diff[\mu]_1(y) \right]&<\infty,\\
    \bE \left[\int \nu(B)\diff[\mu]_2(\nu) \right]&<\infty,\\
    \bE\left[ \int h(\nu)\diff[\mu]_2(\nu) \right]&<\infty,
\end{align*}
and in particular $[\mu]_2(\nu\ll\nu_0)=1$ $\bP$-almost surely.
\end{lemma}
\begin{proof}
We show tightness of the marginals $[\mu_n]_1$ and $[\mu_n]_2$ separately. For the first marginal, we use 
$g$ as tightness function. Using It\^o's formula for $V(\bar Y_t)$, we have 
\begin{align*}
    \diff V(\bar Y_t)
    &= \inner{\Psi(\bar Y_{t-})}{\nabla V(\bar Y_{t-})}\diff t + \int_B\big(V(\b(\bar Y_{t-},b)-V(\bar Y_{t-})\big)\diff N^{\tilde\phi}(t,b).
\end{align*}
Due to the boundedness of the integrand on finite time intervals and \eqref{eq:bdd_expected_intensity},
\begin{align*}
    M_t=\int_{[0,t]\times B} \big(V(\b(\bar Y_{s-},b)-V(\bar Y_{s-})\big)\diff N_c^{\tilde\phi}(s,b),
\end{align*}
is a martingale; see Proposition \ref{prop:PRM_martingale}. Therefore,
\begin{align*}
    0&\leq \bE \left[ V(\bar Y_t) \right]
    = V(y_0) + \bE \left[\int_0^t (\calL^{\tilde\phi_s\nu_0} V)(\bar Y_s)\diff s \right] \\
    &\leq V(y_0) + \bE \left[\int_0^t \Big(-g(\bar Y_s) + \int\ell(\tilde\phi_s(b),\tilde\l(\bar Y_{s-},b))\diff\nu_0(b)\Big) \diff s\right].
\end{align*}
This in turn, due to bounded running costs (see \eqref{eq:boundedRunningCosts}), gives
\begin{align}\label{eq:gtightness}
    \sup_{n\in\N} \bE \left[ \int g(y)\diff[\mu_n]_1(y) \right] <\infty.
\end{align}
Hence, $\{[\mu_n]_1\}_{n\in\N}$ is tight, as $g$ is assumed to have compact sublevel sets.

For tightness of $[\mu_n]_2$, consider first
\begin{align*}
    \sup_{n\in\N}\bE \left[\int \nu(B)\diff[\mu_n]_2(\nu)\right]
    &= \sup_{n\in\N}\bE \left[\frac{1}{t_n}\int_0^{t_n} \phi_s\diff s \right]\\
    &\leq \sup_{n\in\N}\bE \left[\frac{1}{t_n}\int_0^{t_n}\ell(\phi_s,\l(\bar Y_{s-}))+ \l(\bar Y_{s-})\diff s \right]\\
    &<\infty,
\end{align*}
which holds due to \eqref{eq:ell_inequalities}. Combining this with Assumption \ref{cond:Lyapunov}, and the inequalities \eqref{eq:boundedRunningCosts}, \eqref{eq:gtightness}, and \eqref{eq:ell_inequalities}, we obtain
\begin{align}\label{eq:Htightness}
    \sup_{n\in\N}\bE\left[ \int h(\nu)\diff[\mu_n]_2(\nu) \right] <\infty.
\end{align}
This implies tightness of the second marginals $\{[\mu_n]_2:n\in\N\}$. For a compact set $K$, $\l$ is also bounded on $K$, which implies 
\begin{align*}
    \sup_{n\in\N}\bE \left[ \int\re(\nu_{|B_d}\parallel{\nu_d}_{|B_d})\onebold _K (y) \diff\mu_n(y,\nu) \right] <\infty.   
\end{align*}
Thus, $\sup_{n\in\N}\bE \left[ \int\onebold _K (y) \re(\nu\parallel\nu_0)\diff\mu_n(y,\nu)\right]$ is finite. The final claim for the limiting measure $\mu$ follows from Lemma \ref{lem:lsc}.
\end{proof}

\begin{lemma}\label{lem:convergenceJumpPart}
For $f\in C_c^1(E)$, it holds that, as $n \to \infty$,
\begin{align*}
    \int\int f(\beta(y,b))-f(y) \diff\nu(b)\diff\mu_n(y,\nu)
    \to\int\int f(\beta(y,b))-f(y)\diff\nu(b)\diff\mu(y,\nu).
\end{align*}
\end{lemma}
\begin{proof}
Let $K=\supp f$. We have $\cup_{b\in B}\beta(\cdot,b)\inv(K)\subset \hat K$ for some compact set $\hat K$ such that for $\tilde K=K\cup\hat K$ it holds that
\begin{align*}
    f(\beta(y,b))-f(y)
    &= \Big(f(\beta(y,b))-f(y)\Big)\onebold _ {\tilde K}(y).
\end{align*}
Let 
\begin{align*}
    g(y,b)&=f(\beta(y,b))-f(y),
\end{align*}
and
\begin{align*}
    G(y,\nu)=\int g(y,b) \diff\nu(b).
\end{align*}
Then, $G$ is continuous by Lemma \ref{lem:continuousInt}. Combined with $|G(y,\nu)|\leq 2\nu(B)\norm{f}_\infty$ and (see Lemma \ref{lem:tightness})
\begin{align*}
    \sup_{n\in\N}\bE\left[\int\onebold _{\tilde K} (y)\re(\nu\parallel\nu_0)\diff\mu_n(y,\nu)\right]<\infty,\\
    \sup_{n\in\N}\bE\left[\int \nu(B)\diff[\mu_n]_2(\nu)\right]<\infty,
\end{align*}
this implies 
\begin{align*}
    \sup_{n\in\N}\bE\left[\int\onebold _{\tilde K} (y)\nu(B)\log\nu(B)\diff\mu_n(y,\nu)\right]<\infty.
\end{align*}
Using uniform integrability, this in turn implies the claimed convergence,
\begin{align*}
    \int G(y,\nu)\diff\mu_n(y,\nu)\to\int G(y,\nu)\diff\mu(y,\nu).
\end{align*}
\end{proof}

\begin{lemma}
\label{lem:integralLnu}
The limiting measure $\mu$ satisfies, a.s.,
\[
\int(\calL^\nu f)(y)\diff\mu(y,\nu)=0, \textrm{ for all } f\in C_c^1(E).
\]
\end{lemma}
\begin{proof}
Take $f\in C_c^1(E)$. We have $\bP$-a.s.
\begin{align*}
    \int(\calL^\nu f)(y)\diff\mu(y,\nu)
    &=\lim_{n\to\infty}\int(\calL^\nu f)(y)\diff\mu_n(y,\nu)
\end{align*}
due to Lemma \ref{lem:convergenceJumpPart} and $\inner{\Psi}{\nabla f}\in C_b(E)$. We now show that $\int(\calL^\nu f)(y)\diff\mu_n(y,\nu )$ converges to $0$ in probability. By definition of the $\mu _n$s and using It\^o's formula,
\begin{align*}
    &\int(\calL^\nu f)(y)\diff\mu_n(y,\nu )\\
    & \qquad= \frac{1}{t_n}\int_0^{t_n} \calL^{\tilde\phi_s}f(\bar Y_s)\diff s\\
    & \qquad = \frac{1}{t_n}\int_0^{t_n}\Big( \inner{\Psi(\bar Y_{s-})}{\nabla f(\bar Y_{s-})}+\int_B\tilde\phi_s(b)\big( f(\b(\bar Y_{s-},b))-f(\bar Y_{s-}) \big)\diff\nu_0(b)\Big)\diff s\\
    & \qquad = \frac{1}{t_n}\Big( f(\bar Y_{t_n-}) -  f(y_0) - \int_{[0,t_n]\times B} f(\b(\bar Y_{s-},b))-f(\bar Y_{s-})\diff N_c^{\tilde\phi}(s,b)\Big).
\end{align*}
By the Markov inequality and It\^o isometry for PRMs (see Proposition \ref{prop:PRM_martingale}),
\begin{align*}
    &\bP\Big( \Big|\frac{1}{t_n}\int_{[0,t_n]\times B}f(\b(\bar Y_{s-},b))-f(\bar Y_{s-})\diff N_c^{\tilde\phi}(s,b)\Big| \geq\ve\Big)\\
    & \qquad \leq \frac{1}{t_n^2\ve^2}\bE\int_0^{t_n}\int_B\Big(f(\b(\bar Y_{s-},b))-f(\bar Y_{s-})\Big)^2\tilde\phi(s,b)\diff\nu_0(b)\diff s\\
    & \qquad \leq \frac{4\norm{f}_\infty^2}{t_n^2\ve^2}\bE\int_0^{t_n}\int_B\tilde\phi(s,b)\diff\nu_0(b)\diff s\\
    & \qquad = \frac{4\norm{f}_\infty^2}{t_n\ve^2}\bE\int\nu(B)\diff[\mu_n]_2(\nu).
\end{align*}
The final term goes to $0$ as $n\to\infty$, and thus
\begin{align*}
    \frac{1}{t_n}\int_{[0,t_n]\times B} f(\b(\bar Y_{s-},b))-f(\bar Y_s)\diff N_c^{\tilde\phi}(s,b)
    \overset{\bP}{\to}0,
\end{align*}
as $n\to\infty$. Moreover, 
\begin{align*}
    \frac{| f(\bar Y _{t_n-}) - f(y_0)|}{t_n} \leq \frac{2\norm{f} _\infty }{t_n},
\end{align*}
which also goes to 0 with $n$. This shows the claimed convergence, and completes the proof.
\end{proof}
We can now prove the Laplace upper bound in Proposition \ref{prop:LaplaceUpper} using a standard weak convergence argument; see for example \cite{BD19}.
\begin{proof}[Proof of Proposition \ref{prop:LaplaceUpper}]
From Lemmas \ref{lem:tightness}-\ref{lem:integralLnu}, for any convergent subsequence and with $\mu$ the associated limiting measure,
\begin{align*}
    &\liminf_{n\to\infty}\bE\left[\frac1 {t_n}\int_0^{t_n}\int\ell(\tilde\phi_s(b),\tilde\l(\bar Y_{s-},b))\diff\nu_0(b)\diff s\right] \\
    &\qquad  \geq\bE\left[\liminf_{n\to\infty}\frac1 {t_n}\int_0^{t_n}\int\ell(\tilde\phi_s(b),\tilde\l(\bar Y_{s-},b))\diff\nu_0(b)\diff s\right]\\
    &\qquad = \bE \left[\liminf_{n\to\infty}\int C(y,\nu)\diff\mu_n(y,\nu)\right] \\
    &\qquad\geq \bE \left[\int C(y,\nu)\diff \mu(y,\nu)\right],
\end{align*}
where the first inequality holds due to Fatou's lemma and the second inequality due to Lemma \ref{lem:lsc} and the lower semicontinuity of $C(y,\nu)$.

From the choice of $\{ t_n \} _{n\geq 1}$, $\tilde \phi ^n$ and $\mu _n$, and the representation formula, we have,
\begin{align*}
    &\liminf_{T \to \infty} -\frac1 T\log\bE\left[e^{-TF(\eta_T)}\right] \\
    &\qquad= \liminf _{n \to \infty} -\frac1 t_n\log\bE\left[e^{-t_nF(\eta_{t_n})}\right] \\
    &\qquad\geq \liminf _{n\to \infty} \left( \bE \Big[F([\mu_n]_1) + \frac1 {t_n}\int_0^{t_n}\int_B\ell\big(\tilde\phi_t^n(b),\tilde\l(\bar Y_{t-}^n,b)\big)\diff\nu_0(b)\diff t\Big]-\frac1n \right) \\
    &\qquad = \liminf _{n\to \infty} \left( \bE \Big[F([\mu_n]_1) + \frac1 {t_n}\int_0^{t_n}\int_B\ell\big(\tilde\phi_t^n(b),\tilde\l(\bar Y_{t-}^n,b)\big)\diff\nu_0(b)\diff t\Big]\right).
\end{align*}
Using Fatou's lemma, combined with Lemmas \ref{lem:tightness}-\ref{lem:integralLnu}, and that $F \in C_b (\calP (E))$, we obtain
\begin{align*}
& \liminf _{n\to \infty} \left( \bE \Big[F([\mu_n]_1) + \frac1 {t_n}\int_0^{t_n}\int_B\ell\big(\tilde\phi_t^n(b),\tilde\l(\bar Y_{t-}^n,b)\big)\diff\nu_0(b)\diff t\Big]\right) \\
& \qquad \geq \bE \Big[F([\mu]_1) + \int C(y,\nu)\diff \mu(y,\nu)\Big]\\
& \qquad \geq \inf_{\eta \in \calP (E)} \{ F(\eta) + \calI (\eta) \}.
\end{align*}
For the final step we use the definition of $\calI$ along with the properties established for the limiting measure $\mu$. %
This establishes the Laplace upper bound.
\end{proof}

\subsection{Laplace lower bound}
\label{sec:proofLDPLower}
In this section we prove the Laplace lower bound \eqref{eq:LDPLower}.
\begin{proposition}
\label{prop:LaplaceLower}
Let $\{\eta _T\} _{T \geq 0}$ be the sequence of empirical measures associated with the Markov process $Y$. Take $F \in C_b (\calP (E))$ and define $\calI$ as in \eqref{eq:I}. Under Assumptions \ref{cond:statespace}--\ref{cond:nearMinimizer}, we have the Laplace lower bound
\begin{align*}
    \limsup _{T \to \infty} - \frac{1}{T} \log \bE \left[ e ^{-T F (\eta _T)}\right] \leq \inf _{\eta \in \calP (E)} \{ F(\eta) + \calI (\eta) \}. 
\end{align*}
\end{proposition}


\begin{proof}
To prove the Laplace lower bound, it suffices to consider bounded Lipschitz continuous functions $F$ (\cite{BD19}, Cor. 1.10). Therefore, w.l.o.g.\ we can consider $F$ to be such a function with Lipschitz constant $L$ with respect to the Dudley metric $d_{BL}$ on $\calP(E)$.

Take a near minimiser $\eta$ of \eqref{eq:FPlusI} and a corresponding near optimal control $\tilde\phi\in\calR_\eta$, where the corresponding values are $\ve$-close to the optimal solution or control, respectively, for an arbitrary $\ve>0$; we suppress the dependence on $\ve$ in the notation. 
We first show the lower bound for $\eta$-a.e.\ $y_0$. From the variational representation in Proposition \ref{prop:representation}, we have
\begin{align*}
    -\frac{1}{T} \log \bE_{y_0}  \left[ e^{-T F (\eta _T)} \right] \leq \bE_{y_0} \left[ F(\bar \eta_T) + \int\int\ell\big(\tilde\phi(y,b), \tilde\l(y,b)\big)\diff\nu_0(b)\diff\bar\eta_{T}(y) \right]
\end{align*}
for all $T\in[0,\infty)$. As a first step, we show the convergence 
\begin{align*}
    &\lim_{T\to\infty}\bE_{y_0}\Big[ \int\int\ell\big(\tilde\phi(y,b), \tilde\l(y,b)\big)\diff\nu_0(b)\diff\bar\eta_{T}(y) + F(\bar\eta_{T}) \Big]\\
    & \qquad \quad = \int\int\ell\big(\tilde\phi(y,b), \tilde\l(y,b)\big)\diff\nu_0(b)\diff\eta(y) + F(\eta),
\end{align*}
for a to be determined set of initial values $y_0\in S\subset E$ with $\eta(S)=1$. Let $\bP_\eta$ and $\bE_\eta$ denote probability and expectation, respectively, of the process with initial distribution $\eta$, and analogously $\bP_y$ and $\bE_y$ for a specific initial value $y$. 

Let 
\begin{align*}
    D_\eta^T
    &= \bE_\eta\Big| \int\int\ell\big(\tilde\phi(y,b), \tilde\l(y,b)\big)\diff\nu_0(b)\diff\bar\eta_{T}(y) - \int\int\ell\big(\tilde\phi(y,b), \tilde\l(y,b)\big)\diff\nu_0(b)\diff\eta(y) \Big|,
\end{align*}
and 
\begin{align*}
     D_y^T
    &= \bE_y \Big| \int\int\ell\big(\tilde\phi(y,b), \tilde\l(y,b)\big)\diff\nu_0(b)\diff\bar\eta_{T}(y) - \int\int\ell\big(\tilde\phi(y,b), \tilde\l(y,b)\big)\diff\nu_0(b)\diff\eta(y) \Big|.
\end{align*}
By Proposition \ref{prop:A_occupation}, 
\begin{align*}
    \lim_{T\to\infty} D_\eta^T 
    &= \lim_{T\to\infty}\int D_y^T\diff\eta(y) 
    = 0.
\end{align*}
Thus, by Chebychev's inequality for all $c>0$
\begin{align*}
    \lim_{T\to\infty}\eta\{y\in E: D_y^T\geq c\}
    &\leq \lim_{T\to\infty}\frac{1}{c}D_\eta^T\\
    &=0,
\end{align*}
and we have the convergence in probability,
\[
D_y^T\overset{\eta}{\to}0.
\]
Similar to Section \ref{sec:proofLDPUpper}, consider a sequence $t_n\uparrow\infty$ with 
\[
\limsup _{T \to \infty} -\frac{1}{T} \log \bE_{y_0} \left[ e^{-T F(\eta _{T})} \right] = \lim _{n \to \infty} -\frac{1}{t_n} \log \bE_{y_0} \left[ e^{-t_n F(\eta _{t_n})} \right].
\]
Then, for every subsequence of $\{ t_n \}$, there is a further subsequence, again denoted by $n$ and a set $S_1$ with $\eta(S_1)=1$ such that for $y\in S_1$,
\begin{align*}
    \lim_{n\to\infty}D_y^{t_n}
    =0.
\end{align*}
Along this subsubsequence, consider the empirical measures $\bar\eta_{t_n}$. Using Proposition \ref{prop:A_occupation}  once more, there is a set $S_2$ with $\eta(S_2)=1$ and such that for $y\in S_2$ we have $\bar\eta_{t_n}\implies\eta$ $\bP_y$-a.s. Thus, on this set we have $F(\bar\eta_{t_n})\to F(\eta)$ a.s. Define $S=S_1\cap S_2$. For $y_0\in S$ we then have
\begin{align*}
    &\limsup _{T \to \infty} -\frac{1}{T} \log \bE_{y_0} \left[ e^{-T F(\eta _{T})} \right]  \\
    & \qquad \leq \limsup _{n \to \infty} \bE_{y_0} \left[ F(\bar \eta_{t_n}) + \int\int\ell\big(\tilde\phi(y,b), \tilde\l(y,b)\big)\diff\nu_0(b)\diff\bar\eta_{t_n}(y) \right]\\
    & \qquad = F(\eta) + \int\int\ell\big(\tilde\phi(y,b), \tilde\l(y,b)\big)\diff\nu_0(b)\diff\eta(y)\\
    & \qquad \leq \inf_{\eta \in \calP (E)} \{F (\eta) + \calI(\eta) \} + 2\ve,
\end{align*}
where the $2\ve$-term comes from the specific choice of near-optimal $\tilde \phi$ and $\eta$. As $\ve$ was chosen arbitrarily, this proves the lower bound for $y_0\in S$.

Next, we extend this bound to an arbitrary $y_0\in E$. Because $\eta(S)=1$ and $\eta\not\perp\pi$, it holds that $\pi(S)>0$. By $\pi$-irreducibility, there is a $t>0$ with $P(t,y_0,S)>0$. The idea is now to take the empirical measure of the process $Y$ after shifting it by $t$ in time, and use the Markov property to relate $\bE_{y_0} \left[ e^{-T F(\eta _T)} \right]$ to $\bE_{y} \left[ e^{-T F(\eta _T)} \right]$ for $y\in S$.

Take $y\in S$. By the bound established for $y_0 \in S$ above, there is a minimal $T(y,\ve)\in\N$ such that for all $T\geq T(y,\ve)$ we have
\begin{align}
    -\frac{1}{T}\log\bE_y \left[e^{-TF(\eta_T)}\right]\leq\inf_{\eta\in\calP(E)} F(\eta)+I(\eta))+2\ve.
\end{align}
Let $S^i=\{y\in S: T(y,\ve)=i\}$, $i\in\N$. As $P(t,y_0,S)>0$ and $S=\cup_{i\in\N}S^i$, there is an $i_0\in\N$ such that $P(t,y_0,S^{i_0})>0$. Define the $t$-shifted empirical measure $\hat \eta _T$ by
\begin{align*}
    \hat\eta_T
    &= \frac{1}{T}\int_t^{T+t}\delta_{Y_s}\diff s.
\end{align*}
We now use that $F$ is Lipschitz continuous with Lipschitz constant $L$ with respect to $d_{BL}$. Then, 
\begin{align*}
    \norm{F(\eta_T) - F(\hat \eta _T)}&\leq L d_{BL}(\eta _T, \hat \eta _T) \\
    & \leq L \norm{\eta _T - \hat \eta _T } _{TV} \\
    & \leq L 2 \frac{t}{T}.
    %
\end{align*}
Therefore, 
\begin{align*}
    F(\eta _T) \leq F(\hat \eta _T) + 2L \frac{t}{T}.
\end{align*}
It follows that, for $T\geq i_0$,
\begin{align*}
    \bE_{y_0} \left[ \exp\{-TF(\eta_T)\} \right]
    &\geq \exp\{-2Lt\}\bE_{y_0}\Big[ \exp\{-TF(\hat\eta_T)\} 
    \Big]\\
    &= \exp\{-2Lt\}\int_E\bE_{y}\Big[ \exp\{-TF(\eta_T)\} 
    \Big] P(t,y_0,\diff y)\\
    &\geq \exp\{-2Lt\}\int_{S^{i_0}}\bE_{y}\Big[ \exp\{-TF(\eta_T)\} 
    \Big] P(t,y_0,\diff y)\\
    &\geq \exp\Big\{-2Lt -T\Big(\inf_{\eta}\{F(\eta)+I(\eta)\}+2\ve\Big)\Big\} P(t,y_0,S^i).
\end{align*}
Taking the logarithm and letting $T$ go to infinity, we obtain
\begin{align*}
    \limsup _{T \to \infty} -\frac{1}{T} \log \bE_{y_0} \left[ e^{-T F(\eta _T)} \right] \leq \inf_{\eta \in \calP (E)} \{F (\eta) + \calI(\eta) \} + 2\ve.
\end{align*}
As $\ve>0$ was arbitrary the lower bound \eqref{eq:LDPLower} holds.
\end{proof}

\section{Proof of Theorem \ref{thm:zigzagLDP} for the zig-zag process}\label{sec:proof_zigzag}
We now move to the main result for the zig-zag process, Theorem \ref{thm:zigzagLDP}. In Section \ref{sec:zigzagLDPUpper} we consider the zig-zag process in arbitrary dimension and show the Laplace upper bound. Next, we shift focus to the one-dimensional setting. First, in Section \ref{sec:ratePropertiesZigZag} we show the properties of the rate function, stated in Section \ref{sec:zigzag_1drate}. Then, in Section \ref{sec:zigzagLDPLower} we prove the Laplace lower bound for $d=1$. Combined with the upper bound shown in Section \ref{sec:zigzagLDPUpper}, this proves the full Laplace principle, and thus the LDP, when $d=1$.

\subsection{Proof of Laplace upper bound for the zig-zag process}\label{sec:zigzagLDPUpper}
\begin{proof}[Proof  of Theorem \ref{thm:zigzagLDP}, part (i)]
Proving the Laplace upper bound amounts to verifying Assumption \ref{cond:Lyapunov} for the zig-zag process. In particular, we need to show the existence of a suitable Lyapunov function. 
By part (ii) of Assumption \ref{cond:zigzag}, it holds that $\gamma_i\leq\bar\g, i=1,\dots,d$. Let $\d > 0$ and $\a$ be such that $0\leq\bar\g\delta<\alpha<1$. We use the Lyapunov function used in \cite{BRZ19} to prove exponential ergodicity of the zig-zag process: take
\begin{align*}
    V(y)
    &= \alpha U(x) + \sum_{i=1}^d f(v_i\partial_i U(x)) + C_0,
\end{align*}
with
\begin{align*}
    f(s) = \frac12\sign(s)\log(1+\delta|s|).
\end{align*}
Since $\log (1 + \norm{\grad U}) = o(U)$, the function $V$ tends to infinity as $\norm{x} \to \infty$. Thus, $C_0$ can be chosen so that $V$ is non-negative. 

On $C_0(E)$, $e^V$ is not in the domain of the generator. However, the differential-jump expression for the extended generator applies to $e^V$ and we have,
\begin{align*}
    g(x,v) &= -e^{-V(y)} \calL ^{\ext} e^{V(y)} \\
    &=-\alpha \sum _{i=1} ^d v_i \partial _i U(x) - \frac{\delta}{2} \left(\frac{v_i}{1 +\delta |\partial _i U (x)|}\right) ^\top \Hess (U) v \\
     & \qquad + \sum _{i=1} ^d \lambda _i \left( 1 - (1+\delta |v_i \partial _i U(x)|) ^{-\sign (v_i \partial _i U(x))} \right).
\end{align*}
Following calculations in \cite{BRZ19}, %
%
\begin{align*}
    g(y)
    &\geq \min\{1-\alpha,\alpha-\bar\g\delta\}\norm{\nabla U(x)}_1 - \frac{d}{\delta} - \frac{\delta}{2}\onebold_d^\top\Hess U(x)\onebold_d.
\end{align*}
Using Assumption \ref{cond:zigzag}, there exists a constant $C < \infty$ such that
\begin{align*}
    g(x,v) \geq \frac{\min\{1-\alpha,\alpha-\bar\g\delta\}\norm{\nabla U(x)}_1}{2} - C.
\end{align*}
The function $g$ is continuous and the previous display shows that it tends to infinity as $\norm{x} \to \infty$. Because the velocity set $\calV$ is finite, this ensures that $g$ has compact sublevel sets. Moreover, 
\begin{align*}
    \lambda (x,v) = \sum _{i=1} ^d \lambda _i (x,v) \leq \norm{\grad U (x)}_1 + d \bar \gamma \leq \frac{2}{\min\{1-\alpha,\alpha-\bar\g\delta\}}g(x,v) + \tilde C,
\end{align*}
for some other constant $\tilde C <\infty$. This verifies that Assumption \ref{cond:Lyapunov} applies; the condition involving $\nu _c$ is vacuous due to a purely atomic mark measure. Thus, the abstract version of the Laplace upper bound, Proposition \ref{prop:LaplaceUpper} holds for the zig-zag process. This completes the proof. %
%
\end{proof}

\subsection{Proofs for Section \ref{sec:zigzag_1drate}}\label{sec:ratePropertiesZigZag}
%
%
\begin{proof}[Proof of Proposition \ref{prop:ratezigzag_symmetry_diffable}]
We start by proving the symmetry property (i). For arbitrary test functions $g\in C_c^\infty(\R)$, define a new class of test functions on $E$ by $f(x,v)=g(x)$. 
Let $\phi\in\calR_\eta$ and $\tilde\eta(\diff x)=\eta^+(\diff x)-\eta^-(\diff x)$. Then,
    \begin{align*}
        0
        &= \int \calL^\phi f\diff\eta
        = \int vg'(x)\diff\eta
        = \int g'\diff\tilde\eta,
    \end{align*}
    which implies that the distributional derivative of $\tilde\eta$ vanishes. Therefore, $\tilde\eta$ is constant, 
\[
\tilde\eta=c\lebesgue,
\]
for some $c\in\R$. Finiteness of $\tilde\eta$ now implies $\tilde\eta=0$, which proves the claim.

Next, we prove absolute continuity and weak differentiability of $\eta$. For $\phi\in\calR_\eta$, let $\nu$ be defined as
    \begin{align*}
        \nu(\diff x)
        &= \phi^+(x)\eta^+(\diff x) - \phi^-(x)\eta^-(\diff x) \\
        &= \frac{1}{2}\big(\phi^+(x)- \phi^-(x)\big)[\eta]_1(\diff x).
    \end{align*}
    This is a finite signed measure, as $\phi\in L^1(\eta)$. Consider test functions of the form $f(x,v)=vg(x)$, $g\in C_c^\infty(\R)$. Then,
    \begin{align*}
        0&= \int \calL^\phi f\diff\eta \\
        &= \int \left(g'(x) -2vg(x)\phi(y) \right)\diff\eta(y).
    \end{align*}
    It follows that
    \begin{align*}
        \int g'(x)\diff[\eta]_1(x) 
        &= \int 2g(x)\phi^+(x)\diff\eta^+(x) - \int 2g(x)\phi^-(x)\diff\eta^-(x)\\
        &= \int 2 g(x)\diff \nu(x).
    \end{align*}
    Thus, the distributional derivative of $[\eta]_1$ is the finite signed measure $-2\nu$. 
    
To show absolute continuity, consider the function 
    \[
    F(x)=-2\nu\left((-\infty,x]\right).
    \]
The distributional derivative of $[\eta]_1-F\lebesgue$ vanishes, which in turn implies absolute continuity of $[\eta]_1$. Therefore, $\eta^+=\eta^-=\frac12[\eta]_1$ are also absolutely continuous.

Let $\eta(\diff x,\diff v)=\rho(x)\lebesgue(\diff x)\otimes\Unifpm(\diff v)$. The same argument as for absolute continuity also gives us weak differentiability of $\rho$: for a test function $g$,
    \begin{align*}
        \int g'(x)\rho(x)\diff x
        &=\int g(x)\left(\phi^+(x)-\phi^-(x)\right)\rho(x)\diff x.
    \end{align*}
    That is, $\rho'=-(\phi^+-\phi^-)\rho\in L^1(\R)$. This completes the proof.
\end{proof}

\begin{proof}[Proof of Proposition \ref{prop:OptimalControl}]
For notational convenience we only consider the case of an everywhere positive density; the result for the more general case follows in an analogous way. The aim is to minimise
\begin{align*}
    \int\ell(\phi,\l)\diff\eta
    &= \frac{1}{2}\int \big(\ell(\phi^+,\l^+) + \ell(\phi^-,\l^-)\big)\exp(-W(x))\diff x.
\end{align*}

Fix $x \in \bR$ and consider
\begin{align*}
    [0,\infty)\ni\gamma\mapsto\ell(\phi^+,\l^+) + \ell(\phi^-,\l^-),
\end{align*}
where we have that 
\begin{align*}
\ell(\phi^+,\l^+) + \ell(\phi^-,\l^-)
    = \ell(W_+'+\g,\l^+) + \ell(W_-'+\g,\l^-).
\end{align*}
It is now straightforward to verify that the minimiser of the right-hand side of the last display is given by
\begin{align*}
    \g^*&=\frac12\Big(\sqrt{4\l^+\l^-+(W')^2}-|W'|\Big).
\end{align*}
Note that $\phi^+\phi^-=\l^+\l^-$. We now show admissibility of this $\phi$, that is that $\phi\in\calR_\eta$. To see this, use that $\phi$ satisfies the balance equation \eqref{eq:weakDerivative}. Take $f \in C_c ^1 (E)$. Then, by partial integration,
\begin{align*}
    2\int _E L ^\phi f d\eta 
    &= \int _\bR \left( \partial _x f^+  - \partial _x f^- \right) \rho \diff x + \int _{\bR} \rho \left( \phi ^- - \phi ^+\right)\left( f^+ - f^- \right) \diff x\\
    &= \int _\bR \left( \partial _x f^+  - \partial _x f^- \right) \rho \diff x + \int _\bR \rho ' \left( f^+ - f^- \right) \diff x\\
    &= 0.
\end{align*}
It remains to check integrability of $\phi$ with respect to $\eta$. First, we note that $\calI(\eta)<\infty$ implies 
\[
    \phi(y)\geq (vW'(x))_+=:\phi_0(y),
\]
where $\int \phi_0\diff\eta<\infty$. Using once more that $\eta$ has finite rate, $\int\l(y)\diff\eta(y)<\infty$. It follows that
\[
\phi(y)\leq\phi_0(y)+\max\{\l^+(x),\l^-(x)\},
\]
which implies $\phi\in L^1(\eta)$. This confirms admissibility of $\phi$ and the proof is complete.
%
%
\end{proof}

\begin{proof}[Proof of Proposition \ref{prop:fluxRate}]

Every flux pair of finite cost vanishes a.e.\ on the set $\{ \rho = 0\}$. Define $\phi ^+ = \frac a\rho$ and $\phi ^- = \frac b\rho$ on the set $\{ \rho >0\}$ and set both to $\l$ elsewhere. Since $a,b \in L^1(\R)$, integrability w.r.t. $\rho$ holds for $\phi ^\pm$. Moreover, integration by parts and using $b-a = \rho '$ verifies the balance equation used for the stationarity constraint. Thus, from a finite-cost flux pair we can define an admissible control $\phi$ with the same cost. Conversely, every admissible control defines such a flux pair, with the same cost. 
\end{proof}

\begin{proof}[Proof of Proposition \ref{prop:ratefcnEquiv1D}]
Note that it can be checked that
\begin{align}\label{eq:domainGeneratorZigzag}
    \{e^f:f\in C_c^\infty(E)\}
    &\subset D_{++}(L)\\
    &\subset \{f\in C_b(\R\times\{\pm1\}): f(\cdot,\pm1)\in\AC _{loc}(\R),
    f>c>0\}.\nonumber
\end{align}
Note that Assumption \ref{cond:zigzag} is a strict subset of the assumptions given in \cite{BNS21} for the one-dimensional zig-zag process. Moreover,   $\calI(\eta)=\infty$ implies $\calI_{DV}(\eta)=\infty$ as we know an LDP holds with rate function $\calI_{DV}$ and the LDP upper bound with rate function $\calI$ holds, so that $\calI_{DV}\geq\calI$. Thus, it suffices to consider measures 
\begin{align*}
    \eta (\diff x, \diff v) = \rho(x) \diff x \otimes \Unifpm (\diff v),
\end{align*}
where $\rho \in W ^{1,1}(\bR)\subset C_0(\R)$.

To show equality, we first write $\calI_{DV}$ in a more convenient form. For $u \in \calD _{++} (L)$, it holds a.e.\ that
\begin{align*}
    | (u^\pm) '| \leq \norm{Lu} _\infty + 2 \norm{u} _\infty \lambda ^\pm. 
\end{align*}
For an arbitrary $u \in \calD _{++} (L)$, define $h^\pm (x) = \log u(x,\pm1)$ and $k= h^+ - h^-$. Because $\inf u > 0$ and $\int \rho (\lambda ^+ + \lambda ^-)\diff x < \infty$, the derivatives of $\log u^\pm$ are integrable with respect to $\rho$. Moreover, $h^\pm, k\in C_b(\R)$. Using integration by parts, with $L$ the zig-zag generator, %
\begin{align*}
    - \int _E \frac{Lu}{u} d\eta 
    &= \frac{1}{2} \int _\bR \left( -\rho k' - \rho \lambda ^+ (e^{-k} -1) - \rho \lambda ^- (e^k - 1) \right)\diff x\\
    &= \frac{1}{2} \int _\bR q(x, k(x))\diff x,
\end{align*}
where
\begin{align*}
q(x,k) &= \rho' (x) k - \rho (x) \lambda ^+ (x) (e^{-k} - 1) - \rho(x) \lambda ^- (x) (e^k -1).
\end{align*}
Recall the flux formulation \eqref{eq:Iflux}. If we define
\begin{align*}
    S(x)
    =\sup _{k\in\R} q(x,k),
\end{align*}
pointwise for a.e.\ $x$,
\begin{align*}
   S(x) & = \sup_{k \in \bR} \left\{ \rho' (x) k - \rho(x) \lambda ^+(x) (e^{-k} -1) -\rho (x) \lambda ^- (x) (e^k - 1)  \right\} \\
    &= \inf _{a,b \geq 0, b-a = \rho '} \left\{ j_+(x, \rho (x), a(x)) + j_- (x, \rho (x), b(x)) \right\}.
\end{align*}
That the right-hand side is an upper bound for $S(x)$ can be easily seen by applying \eqref{eq:ell_Legendre}. For the reverse direction, 
first consider a point $x$ at which $\rho(x) \lambda ^\pm (x) > 0$. Then, $q(x,\cdot)$ has  a unique maximiser $k^*$ that satisfies
\begin{align*}
    \rho'+\rho\l^+e^{-k^*}-\rho \l^- e^{k^*}=0.
\end{align*}
Choosing $\phi^+=\l^+e^{-k^*}$ and $\phi^-=\l^-e^{k^*}$ gives the desired inequality. Next, suppose $x$ is such that $\rho(x) \lambda ^+ (x) > 0$ and $\rho(x) \lambda ^- (x) = 0$. Then, direct maximisation of $q$ gives $\ell (-\rho' (x), \rho(x) \lambda ^+ (x))$ if $\rho' (x) \leq 0$ and $+\infty$ otherwise. Analogously, if $\rho(x) \lambda ^+ (x) = 0$ and $\rho(x) \lambda ^- (x) > 0$, the supremum becomes $\ell (\rho ' (x), \rho(x) \lambda ^- (x))$
if $\rho ' (x) \geq 0$ and $+\infty$ otherwise. If both terms are zero, the supremum becomes 0 for $\rho' (x) =0$ and $+\infty$ otherwise. In all cases, the desired bound holds and thus the claimed equality holds also when the reference rates vanish (although a finite maximiser may then not exist). 

We now upgrade the pointwise identity just shown to hold for the corresponding integrals. First, the equality
\begin{align*}
    \inf_{\substack{a,b\geq0\\ b-a=\rho'}} \int_\bR   j_+(x, \rho (x), a(x)) + j_- (x, \rho (x), b(x)) \diff x = \int_\bR S(x)\diff x,
\end{align*}
holds as the $\geq$-inequality is obvious, and the $\leq$-inequality follows from using the explicit optimal control in Proposition \ref{prop:OptimalControl}; recall that the optimal control was obtained by pointwise minimisation. It remains to show that
\begin{align}\label{eq:DVSupGeqInf}
    \sup_{k \in C_c ^\infty (\bR)} \int _\bR q(x, k(x))\diff x 
    &= \sup_{u \in D_{++}(L)}\int _\bR q(x, \log(u(x,+1)) - \log (u(x,-1)))\diff x \\
    &= \int _\bR S(x)\diff x.
\end{align}
Here, the $\leq$-inequality is immediate (recall \eqref{eq:domainGeneratorZigzag}). Thus, we move to show the reverse inequality,
\begin{align*}
    \sup_{k \in C_c ^\infty (\bR)} \int _\bR q(x, k(x))\diff x\geq\int _\bR S(x)\diff x.
\end{align*}
Consider $N\in\N$, and define
\begin{align*}
    S_{N} (x) = \sup _{|r | \leq N} q(x,r).
\end{align*}
Because $q$ is measurable in the first argument and continuous in the second, there exists a measurable maximiser
\begin{align*}
    r_{N}(x) \in [-N,N]\quad\text{such that}\quad
    q(x, r_{N} (x)) = S_{N}(x),
\end{align*}
for a.e.\ $x$. Fix a compact interval $K\subset \bR$ and define the finite measure
\begin{align*}
\mu _K (\diff x) = \left( |\rho ' (x) | + \rho(x) \lambda ^+ (x) + \rho(x) \lambda ^- (x) \right) \onebold \{ x \in K\} \diff x.
\end{align*}
Then $C_c ^\infty (\bR)$ is dense in $L^1 (\mu_{K})$. Let $\tilde r_N = r_{N}$ on $K$ and $\tilde r _N = 0$ on $\R\setminus K$.  There exists a sequence $\{ k_n \} _{n \geq 1} \subset C_c ^\infty (\bR)$, supported in $K$, such that in $L^1 (\mu _{K})$,
\begin{align*}
    k_n \to \tilde r_{N},\quad\text{for } n \to \infty,
\end{align*}
and without loss of generality we can assume $|k_n| \leq N + 1$ for all $n$.
Moreover,
\begin{align*}
    |q(x, k_n (x)) - q(x, \tilde r _N (x)) | \leq C_N \left( | \rho ' (x) | + \rho(x) \lambda ^+ (x) + \rho(x) \lambda ^- (x) \right) |k_n (x) - \tilde r_N (x) |
\end{align*}
for some constant $C_N$ such that by integrating over $K$, we obtain
\begin{align*}
    \int _{K} | q(x, k_n (x)) - q(x, \tilde r_N (x))|\diff x \leq C_N \int _{K} |k_n (x) - \tilde r _N (x)| \mu _{K} (\diff x),
\end{align*}
where the right-hand side goes to 0 as $n \to \infty$. It follows that, as $n \to \infty$, 
\begin{align*}
    \int _{\bR} q(x, k_n (x))\diff x 
    &\to \int _{ K} q(x, \tilde r _N (x))\diff x
    = \int _K S_{N} (x)\diff x.
\end{align*}
This gives the required lower bound on the supremum,
\begin{align*}
    \sup _{k \in C_c ^\infty (\bR)} \int _{\bR} q(x, k(x))\diff x \geq \int _K S_{N } (x)\diff x.
\end{align*}
Taking $N \to \infty$, we have $S_{N} (x)\uparrow S(x)$. By monotone convergence,
\begin{align*}
    \sup _{k \in C_c ^\infty (\bR)} \int _\bR q(x, k(x))\diff x \geq \int _K S(x)\diff x.
\end{align*}
As the last step, we let the compact interval $K$ grow to all of $\bR$. Because $S$ is non-negative, applying monotone convergence once more gives \eqref{eq:DVSupGeqInf}.

Combining the above, we have the sequence of equalities,
\begin{align*}
     \calI_{DV}(\eta)
     &= 
    \frac{1}{2} \sup_{u \in D_{++}(L)}\int _\bR q(x, \log(u(x,+1)) - \log (u(x,-1)))\diff x \\
     &=\frac{1}{2}\sup _{k \in C_c ^\infty (\bR)} \int _\bR q(x, k(x))\diff x\\
     &= \frac{1}{2}\inf_{\substack{a,b\geq0\\ b-a=\rho'}} \int_\bR  j_+(x, \rho (x), a(x)) + j_- (x, \rho (x), b(x)) \diff x \\
     &= \calI(\eta).
\end{align*}
This completes the proof.
\end{proof}

\subsection{Proof of Laplace lower bound for zig-zag in one dimension}\label{sec:zigzagLDPLower}

For a given $F\in C_b(\calP(E))$ we consider the functional \eqref{eq:FPlusI}. Making use of the properties of the rate function in Section \ref{sec:ratePropertiesZigZag}, we show that there is a near minimiser $\eta$ and a corresponding near optimal control $\phi\in\calR_\eta$ in the control problem \eqref{eq:ratezigzag} for $\calI(\eta)$, such that Assumption \ref{cond:nearMinimizer} is fulfilled. Then, by part (ii) of Theorem \ref{thm:LDP} the LDP lower bound also holds. We start by stating the supporting Lemmas \ref{lem:smoothApprox}--\ref{lem:irreducibility}, then prove part (ii) of Theorem \ref{thm:zigzagLDP}. The section ends with the proofs of the lemmas. 

Let $p \propto e^{-U}$ denote the position density of the target measure $\pi$. Then, in one dimension, Assumption \ref{cond:zigzag} implies that $U'$ has the outward sign in both tails. For sufficiently large $c > 0$, 
\begin{align*}
    \int _c ^\infty U' e^{-U} \diff x = e^{-U(c)},
\end{align*}
and
\begin{align*}
    \int _{-\infty} ^{-c} (-U') e^{-U} \diff x = e^{- U(-c)}.
\end{align*}
Therefore, it holds that 
\begin{align*}
    \int _{\bR} \left( \lambda ^+ (x) + \lambda ^- (x)  \right) p(x) \diff x < \infty. 
\end{align*}
The original rates satisfy the balance equation for the density $p$ and have zero entropy cost, so that
\[
    \calI (\pi \otimes \Unifpm) = 0.
\]

The finite rate measure $\eta$ must be of the form \eqref{eq:etaWithFiniteRate}. We could also consider the mixture sequence $\eta_n=(1-\d_n)\eta+\d_n\pi\otimes\Unifpm$ for $\d_n\to0$ as it has the rate 
\begin{align*}
    \calI(\eta_n)\leq(1-\d_n)\calI(\eta)+\d_n\calI(\pi\otimes\Unifpm)=(1-\d_n)\calI(\eta)\to\calI(\eta)
\end{align*}
and $F(\eta_n)\to F(\eta)$. Thus, w.l.o.g. let $\eta$ be of the form, 
\begin{align*}
    \eta(\diff y)=\rho(x)\diff x\otimes\Unifpm(\diff v)\quad\text{for }\rho(x)=\exp(-W(x))\in W^{1,1}(\R)
\end{align*}
with explicit optimal control $\phi$ according to Proposition \ref{prop:OptimalControl} which is strictly positive everywhere as $\l$ is strictly positive.


We first show that we can choose $\eta$ with a smooth density. 

\begin{lemma}[Smooth approximation]\label{lem:smoothApprox}
Let 
\begin{align*}
    \eta_m(\diff y)=\rho_m(x)\lebesgue(\diff x)\otimes\Unif(\diff v)
\end{align*}
where we consider the mollified sequence of densities $\rho_m=\rho*r_m$ where the unscaled $r$ is a standard mollifier. Then 
\begin{align*}
    \eta_m\implies\eta\quad\text{and}\quad \limsup_{m\to\infty}\calI(\eta_m)\leq\calI(\eta).
\end{align*}
\end{lemma}

Because $F$ is continuous, the approximation in Lemma \ref{lem:smoothApprox} shows that, by 
choosing $m$ sufficiently large, we can choose a near minimiser of \eqref{eq:FPlusI} whose density is smooth and strictly positive. Proposition \ref{prop:OptimalControl} then gives continuous, strictly positive controlled intensities $\phi$. %
%
%
Now take a fixed initial position $x_0 \in \calX$ and a finite terminal time $T < \infty$. Because the process moves at unit speed, 
\begin{align*}
    |X _t - x_0| \leq T, \ \ t \in [0,T],
\end{align*}
and it follows that 
\begin{align*}
    \sup _{x: \ |x - x_0| \leq T, \ v \in \calV} \phi (x,v) < \infty. 
\end{align*}
Therefore, thinning of the underlying PRM gives uniqueness on each finite time interal $[0,T]$. The number of switches up to time $T$ is dominated by a Poisson random variable with mean 
\begin{align*}
    T \sup _{x: \ |x - x_0| \leq T, \ v \in \calV} \phi (x,v).
\end{align*}
Thus, the controlled process $Y ^\phi$ is non-explosive. 

\begin{lemma}[Invariance]
\label{lem:invariance}
$Y^\phi$ has invariant measure $\eta$. 
\end{lemma}

\begin{lemma}[Irreducibility]\label{lem:irreducibility}
$Y^\phi$ is $\eta$-irreducible.
\end{lemma}

With Lemmas \ref{lem:smoothApprox}--\ref{lem:irreducibility}, we can now complete the proof of the lower bound for the zig-zag process in one dimension.
\begin{proof}[Proof of Part (ii) of Theorem \ref{thm:zigzagLDP}]
The original rates $\lambda ^\pm$ are continuous and strictly positive. The arguments for invariance and irreducibility, used to prove Lemmas \ref{lem:invariance} and \ref{lem:irreducibility}, respectively, can be applied for these rates as well. This, combined with the position density $p$ being proportional to $e^{-U}$, shows that the original process is irreducible with respect to $\pi \otimes \Unifpm$, and the corresponding zig-zag process has this as its unique invariant measure.

Fix $\ve >0$. By Lemma \ref{lem:smoothApprox}, and the mixture argument preceding it, we can choose an $\ve$-minimiser $\eta$ of $F+\calI$ with a smooth, strictly positive position density. Because both $\eta$ and $\pi \otimes \Unifpm$ have strictly positive position densities, the two measures are equivalent.
 Moreover, Proposition \ref{prop:OptimalControl} gives a continuous, strictly positive optimal control $\phi$ for $\eta$. The construction following Lemma \ref{lem:smoothApprox} gives a unique non-explosive strong solution for this control, and Lemmas \ref{lem:invariance}--\ref{lem:irreducibility} establish that $\eta$ is invariant and the controlled process $Y^\phi$ is $\eta$-irreducible. This verifies Assumption \ref{cond:nearMinimizer}. The lower bound now follows from Theorem \ref{thm:LDP} and, together with the upper bound of Part (i) of Theorem \ref{thm:zigzagLDP}, this gives the one-dimensional LDP for the zig-zag process.
\end{proof}

\begin{proof}[Proof of Lemma \ref{lem:smoothApprox}]
The weak convergence $\eta_m \Rightarrow \eta$ holds as $\rho_m\to\rho$ in $W^{1,1}(\R)$, so in particular in $L^1(\R)$. It remains to show the cost convergence. We use the flux formulation of the rate function, see Proposition \ref{prop:fluxRate}. Let $\phi_m$ be the optimal control intensities corresponding to $\eta_m$. Define
\begin{align*}
    \omega _m = \left(\sup _{|x-z| \leq 1/m} |\log \lambda ^+ (x) - \log \lambda^+ (z)| \right) \vee \left(\sup _{|x-z| \leq 1/m} |\log \lambda ^- (x) - \log \lambda^- (z)| \right). 
\end{align*}
Strict positivity and continuity of the rates $\lambda$, combined with Assumption \ref{cond:zigzag1D}, imply that $\omega _m \to 0$ as $m \to \infty$. Moreover, Tonelli's theorem, along with comparison of the rates at points that differ by at most $1/m$, gives
\begin{align*}
    \int _\bR \left( \lambda ^+ (x) + \lambda ^- (x) \right) \rho _m (x) \diff x \leq e^{\omega _m} \int _\bR \left( \lambda ^+ (x) + \lambda ^- (x) \right) \rho (x) \diff x < \infty.
\end{align*}
The representation derived in Proposition \ref{prop:fluxRate} therefore applies also to $\eta _m$; see the comment right after the proposition. 

To move to a flux representation, define
\begin{align*}
    a&=\rho\phi^+,\quad b=\rho\phi^-,\quad a_m = a*r_m,\quad b_m = b*r_m
\end{align*}
These are nonnegative and we have the following version of balance equation \eqref{eq:weakDerivative}:
\[ 
b_m-a_m=\rho_m'.
\]
Due to joint convexity of $j_+(x,\cdot,\cdot)$, we have, for every $x\in\R$,
\begin{align*}
    j_+(x,\rho_m(x),a_m(x))
    &= j_+\big(x,\rho*r_m(x), a*r_m(x)\big)\\
    &\leq \int_\R j_+(x,\rho(z), a(z)) r_m(x-z)\diff z,
\end{align*}
so that
\begin{align*}
    \int_\R j_+(x,\rho_m(x),a_m(x)) \diff x
    &\leq \int_\R\int_\R j_+(x,\rho(z), a(z)) r_m(x-z)\diff z \diff x\\
    &= \int_\R \underbrace{\int_\R j_+(x,\rho(z),a(z)) r_m(x-z)\diff x}_{=:J_m^{+}(z)}\diff z
\end{align*}
It now suffices to find an integrable majorant.
By the definition of $j_+$, we have
\begin{align*}
    J_m^{+}(z)
    &= \int_\R \Big(a(z)\log\frac{a(z)}{\rho(z)\l^+(x)}-a(z)+\rho(z)\l^+(x)\Big)r_m(x-z)\diff x\\
    &= a(z)\log\frac{\phi^+(z)}{\l^+(z)} - a(z)  \\
    & \qquad + a(z) \int _\R \log \frac{\l^+ (z)}{\l^+ (x)} r_m(x-z) \diff x + \rho(z) \int _\R \l^+ (x) r_m(x-z)\diff x \\
    &= j_+ (z, \rho(z), a(z)) + a(z) \int _\R\log \frac{\l^+ (z)}{\l^+ (x)} r_m (x-z) \diff x \\
    & \qquad + \rho(z) \int _\R \left(\l^+ (x)- \l ^+ (z) \right)r_m(x-z)\diff x,
\end{align*}
where in the second equality we add and subtract $\rho (z) \l ^+ (z)$. Next, whenever $r_m(x-z) \neq 0$, it holds that $|x-z| \leq 1/m$, and therefore
\begin{align*}
    \left|\log \frac{\l^+ (z)}{ \l ^+ (x)} \right| \leq \omega _m.
\end{align*}
We can thus bound the integrals in the expansion of $J_m ^{+}$ according to 
\begin{align*}
    \left| a(z) \int _\R\log \frac{\l^+ (z)}{\l^+ (x)} r_m (x-z) \diff x  \right| \leq \omega _m a(z),
\end{align*}
and
\begin{align*}
    \left| \rho(z) \int _\R\left(\l^+ (x)- \l ^+ (z) \right)r_m(x-z)\diff x \right| \leq (e^{\omega _m} -1) \rho (z) \lambda ^+ (z).
\end{align*}
Because $j_+ \geq 0$, it follows that
\begin{align*}
    0 &\leq J_m^{+}(z) \\
    &\leq j_+ (z, \rho(z), a(z)) + \omega_m a(z)  + (e^{\omega _m} -1) \rho (z) \lambda ^+ (z)\\
    &\leq j_+ (z, \rho(z), a(z)) + a(z)  + (e -1) \rho (z) \lambda ^+ (z)
\end{align*}
for $m$ sufficiently large. The right-hand side is integrable, due to all three terms being integrable, and thus so is $J_m ^{+}$ for sufficiently large $m$. 

In the limit $m\to \infty$, we have $\omega _m \to 0$. It follows that, for a.e.\ $z$,
\begin{align*}
J_m^{+}(z) \to j_+ (z, \rho(z), a(z)),
\end{align*}
and by dominated convergence (using the integrability of the upper bound for $J_m ^{+}$), as $m \to \infty$,
\begin{align*}
    \int _\bR J_m^{+}(z) \diff z \to \int_\R j_+ (z, \rho(z), a(z)) \diff z. 
\end{align*}

We proceed analogously with $j_-$, and define $J_m^{-}$ accordingly. Thus, we obtain
\begin{align*}
    \limsup_{m\to\infty}\calJ(\rho_m,a_m,b_m)
    & = \limsup_{m\to\infty} \frac{1}{2}\int_\R  j_+ (z, \rho_m(z), a_m(z)) + j_- (z, \rho_m(z), b_m(z)) \diff z\\
    &\leq\limsup_{m\to\infty} \frac{1}{2} \int_\R  J_m^{+}(z) + J_m^{-}(z) \diff z \\
    &= \frac12\int_\R j_+ (z, \rho(z), a(z)) + j_- (z, \rho(z), b(z))\diff z\\
    &= \calJ (\rho, a, b).
\end{align*}
This shows that $\limsup_{m\to\infty}\calI(\eta_m)\leq\calI(\eta)$.
\end{proof}

\begin{proof}[Proof of Lemma \ref{lem:invariance}]
As $\phi$ is continuous, $C_c^1(E)$ is a core for the generator $\calL^\phi$ on $C_0(E)$ of $Y^{\phi}$ (see, e.g., \cite[Corollary 6.2]{Holderrieth21}). Thus, by Echeverria's theorem $\int L^\phi f\diff\eta=0$ for all $f\in C_c^1(E)$ implies the invariance of $\eta$, see \cite[Proposition 4.9.2]{EK86}.
\end{proof}

\begin{proof}[Proof of Lemma \ref{lem:irreducibility}]
Take $A \subset E$ measurable with $\eta (A) > 0$. We show 
\begin{align*}
    \int_0^\infty P ^\phi (t,y_0,A)\diff t
    &= \bE_{y_0}\int_0^\infty\onebold_{A} (Y^\phi _t) \diff t
    >0.
\end{align*}
There is a $w \in \{ \pm 1\}$ such that $\eta(A\cap(\R\times\{w\}))>0$. Let $B = \{ x \in \bR: (x,w) \in A \}$ which has positive Lebesgue measure due to the equivalence of $\eta$ and $\lebesgue\otimes\Unifpm$. It now suffices to show that from any initial state $y_0$, the process has positive probability of traversing a bounded interval $(l,r)$, $l<r$, with velocity $w$, for which $\lebesgue (B \cap (l,r))>0$. Because the process moves at unit speed, it will then spend time $\lebesgue (B \cap (l,r))$ in $B \times \{w\}$ during this traversal of the interval. This implies $\bP _{y_0}\big(\int_0^\infty\onebold_{B \times \{w\}} (Y^\phi _t) \diff t>0\big)>0$, which in turn implies the claim.

To show this, for fixed $l,r$, suppose first that $w = 1$. From $y_0$, with at most two switches we can have that the process reaches a point to the left of $l$ with velocity $1$ and then covers $[l,r]$ without switching. We can achieve such trajectories in a way such that all lie in a fixed compact interval. On this interval, $\phi$ is strictly positive, continuous, and bounded from above and away from 0. It follows that the event has positive probability. The case $w=-1$ is treated completely analogously. For both cases, the required positive probability then holds.

\end{proof}

\section{Auxiliary results}\label{sec:auxiliary}

\begin{lemma}[Tightness function, (\cite{BD19}, Lemma 2.9 and Lemma 2.11)]
Let $\calX$ be a Polish space. $(\mu_n)\subset\calP(\calX)$ is tight if and only if there is a tightness function $g:\calX\to[0,\infty]$, i.e. a measurable function with relatively compact level sets and
\begin{align*}
    \sup_{n\in\N}\int g(x)\mu_n(\diff x)<\infty.
\end{align*}
Furthermore, consider a collection of random probability measures, $(\Lambda_a)_{a\in A}$ taking values in $\calP(\calX)$ with $\l_a=\bE\Lambda_a$. Then $(\Lambda_a)_{a\in A}$ is tight if and only if $(\l_a)_{a\in A}$ is tight.
\end{lemma}

\begin{lemma}[Continuity of $(y,\nu)\mapsto\int f(y,b)\diff\nu(b)$]\label{lem:continuousInt}
Let $f\in C_b(E\times B)$ and $E\times\calM(B)\ni(y,\nu)\mapsto G(y,\nu)=\int f(y,b)\diff\nu(b)$. Then $G$ is continuous. 
\end{lemma}
\begin{proof}
Let $(y_n,\nu_n)\to(y,\nu)$. Then $\nu_n(B)\to\nu(B)$ and there is a compact set $K_\ve\subset B$ such that $\sup_{n\in\N}\nu_n(K_\ve^c)<\ve$ as $\{\nu_n:n\in\N\}$ is tight. Then 
\begin{align*}
    \sup_{b\in K_\ve}|f(y_n,b)-f(y,b)|\to0
\end{align*}
such that
\begin{align*}
    |\int_{K_\ve} f(y_n,b)-f(y,b)\diff\nu_n(b)|
    \leq \sup_{b\in K_\ve}|f(y_n,b)-f(y,b)|\nu_n(K_\ve)           \to 0
\end{align*}
and
\begin{align*}
    |\int_{K_\ve^c} f(y_n,b)-f(y,b)\diff\nu_n(b)|
    \leq 2\norm{f}_\infty\nu_n(K_\ve^c)
    \leq 2\norm{f}_\infty\ve.
\end{align*}
As also
\begin{align*}
    \int f(y,b)\diff\nu_n(b)\to\int f(y,b)\diff\nu(b)
\end{align*}
due to $f\in C_b(E\times B)$ and $\nu_n\to\nu$ we get continuity of $G$ as $|G(y_n,\nu_n)-G(y,\nu)|\leq |G(y_n,\nu_n)-G(y,\nu_n)| + |G(y,\nu_n)-G(y,\nu)|$.
\end{proof}

The following uses some of the notation from Section \ref{sec:representation}.

\begin{proposition}[PRMs, martingales, It\^o isometry, \cite{IW81}] 
\label{prop:PRM_martingale}
Let $G:\M\times [0,\infty)\times B\to\R$ be $\calP\calF\otimes\calB(B)$-$\calB[0,\infty)$-measurable and $\tilde\phi\in\calA_\infty$. If
\begin{align*}
    \bE\Big[\int_0^t\int_{B} |G(s,b)|\tilde\phi(s,b)\diff\nu_0(b)\diff s\Big]<\infty
\end{align*}
for all $t$ then
\begin{align*}
    M_t=\int_{[0,t]\times B} G(s,b)\diff N_c^{\tilde\phi}(s,b)
\end{align*}
is a martingale. Under the additional assumption 
\begin{align*}
    \bE\Big[\int_0^t\int_{B} |G(s,b)|^2\tilde\phi(s,b)\diff\nu_0(b)\diff s\Big]<\infty
\end{align*}
$M_t$ is a square integrable martingale and the It\^o isometry
\begin{align*}
    \bE\Big(\int_{[0,t]\times B} G(s,b) N_c^{\tilde \phi}(\diff s,\diff b)\Big)^2
    &= \bE\Big[\int_0^t\int_B G(s,b)^2\tilde\phi(s,b)\diff\nu_0(b)\diff s\Big],
\end{align*}
holds.
\end{proposition}

\begin{lemma}[Well-posedness of martingale problem]\label{lem:wellPosed}
The martingale problem associated with $\calL$ on $C_c^1(E)$ is well posed under Assumption \ref{cond:wellposed}.
\end{lemma}
\begin{proof}
\begin{align*}
    M_t ^f = f(\tilde Y _t) - f(\tilde Y _0) - \int _0 ^t \calL f(\tilde Y _s) \diff s,
\end{align*}
is a martingale for all $f\in C_c^1(E)$, as by the It\^o formula 
\begin{align*}
    &f(\tilde Y _t) - f(\tilde Y _0)\\
    =& \int _0 ^t \langle \Psi (\tilde Y _{s-}), \grad f (\tilde Y _{s-}) \rangle \diff s + \int _{(0, t]\times B} \left( f(\beta (\tilde Y_{s-},b)) - f(\tilde Y_{s-}) \right) N^{\tilde\l} (\diff s, \diff b)\\
    =& \int _0 ^t \langle \Psi (\tilde Y _{s-}), \grad f (\tilde Y _{s-}) \rangle \diff s + \int_{(0, t]}\int _{B} \left( f(\beta (\tilde Y_{s-},b)) - f(\tilde Y_{s-}) \right) \tilde \l (\tilde Y _{s-}, b) \nu _0 (\diff b)\diff s + \\
    &\quad\int_{(0, t]\times B} f(\beta (\tilde Y_{s-},b)) - f(\tilde Y_{s-}) N_c^{\tilde\l}(\diff s,\diff b)\\
    =& \int \calL f(\tilde Y_s)\diff s + M_t^f,
\end{align*}
where $M_t$ is indeed a martingale, see Proposition \ref{prop:PRM_martingale}. Then (\cite{EK86}, Proposition 4.4.1) implies well-posedness of the $(\calL_{|C_c^1(E)}, \mu)$ martingale problem for all initial distributions $\mu\in\calP(E)$. 
\end{proof}

We also use the following corollary of Birkhoff's ergodic theorem in continuous time.

\begin{proposition}[Ergodicity]
\label{prop:A_occupation}
Let $Y=(Y_t)_{t\ge0}$ be a time-homogeneous, $\eta$-irreducible Markov process on a measurable state space $(E,\calE)$, and let $\eta$ be an invariant probability measure for $Y$. Then $\eta$ is ergodic. Thus, when started from its invariant law $\eta$ it holds for every $f\in L^1(E,\eta)$
\begin{align*}
\frac1T\int_0^T f(Y_t)\,dt \to \int_E f\,d\eta
\qquad\textrm{a.s. and in $L^1$ as }T\to\infty.
\end{align*}
In particular, for $\eta$-a.e. initial value $y_0$ it holds for the empirical measure $\eta_T$ that
\begin{align*}
\eta_T \Rightarrow \eta
\qquad\textrm{$\bP_{y_0}$-a.s.\ as }T\to\infty.
\end{align*}
\end{proposition}

\begin{proof}
By a standard argument every invariant set has $\eta$-measure either $0$ or $1$, i.e. it is ergodic. Hence, if $Y_0\sim\eta$, then $(Y_t)_{t\ge0}$ is a stationary ergodic process.
Therefore, for every $f\in L^1(E,\eta)$, Birkhoff's ergodic theorem (see e.g. \cite{kallenberg21} Corollary 25.9) yields
\begin{align*}
\frac1T\int_0^T f(Y_t)\,dt \to \int_E f\,d\eta
\qquad\textrm{a.s. and in $L^1$\ as }T\to\infty.
\end{align*}
To deduce weak convergence of the empirical measures, fix a countable
convergence-determining class $(f_k)_{k\in\N}\subset C_b(E)$. On an event of probability
one, the above convergence holds simultaneously for all $k$. Now using $\bP(A)=\int_E\bP_{y_0}(A)\diff\eta(y_0)$ (for all measurable $A$ on the path space) we get for $\eta$-a.e. $y_0$
\[
\eta_T \Rightarrow \eta
\qquad\text{$\bP_{y_0}$-a.s. as }T\to\infty.\qedhere
\]
\end{proof}

\begin{lemma}\label{lem:rate_jumpkernelIntensity}
Let $\beta(y,\cdot)$ be injective, possibly except on a $\nu_0$-null set. Let $\tilde\phi\in\calR_\eta$. Then
\begin{align*}
    \int_E\int_B\ell\big(\tilde\phi(y,b), \tilde\l(y,b)\big)\diff\nu_0(b) \diff \eta(y)
    &= \int_E \ell(\phi(y),\l(y)) + \phi(y)\re(\bar Q(y,\cdot)\parallel Q(y,\cdot))\diff\eta(y),
\end{align*}
where we use the notation
\begin{align*}
    \phi(y)&=(\tilde\phi(y,\cdot)\nu_0)(B),\quad
    \bar Q(y,\cdot)=\begin{cases}
        \frac{1}{\phi(y)}\beta(y,\cdot)_\#(\tilde\phi(y,\cdot)\nu_0),&\text{if }\phi(y)>0,\\
        Q(y,\cdot),&\text{else}.
    \end{cases}
\end{align*}
\end{lemma}
\begin{proof}
Consider for fixed $y\in E$ 
\begin{align*}
    \int\ell(\tilde\phi(y,b),\tilde\l(y,b))\diff\nu_0(b)
    &= \int\ell\Big(\frac{\tilde\phi(y,b)}{\tilde\l(y,b)} \Big)\tilde\l(y,b)\diff\nu_0(b)\\
    &= \int\ell\Big(\frac{\diff\tilde\phi(y,b)\nu_0(b)}{\diff\tilde\l(y,b)\nu_0(b)}\circ\beta(y,\cdot)^{-1} \Big)\diff\beta(y,\cdot)_\#(\tilde\l(y,b)\nu_0(b))\\
    &= \int\ell\Bigg(\frac{\diff\beta(y,\cdot)_\#(\tilde\phi(y,b)\nu_0)}{\diff\beta(y,\cdot)_\#(\tilde\l(y,b)\nu_0)}\Bigg)\diff\beta(y,\cdot)_\#(\tilde\l(y,b)\nu_0(b))\\
    &= \int\ell\Bigg(\frac{\phi(y)}{\l(y)}\frac{\bar Q(y,\diff y')}{Q(y,\diff y')}\Bigg)\l(y)Q(y,\diff y').
\end{align*}
Then $\phi(y)\bar Q(y,\cdot)\ll\l(y)Q(y,\cdot)$. Then, by straightforward calculation
\begin{align*}
    &\int_E\ell\Bigg(\frac{\phi(y)}{\l(y)}\frac{\bar Q(y,\diff y')}{Q(y,\diff y')}\Bigg)\l(y)Q(y,\diff y')\\
    &= \ell(\phi(y),\l(y)) + \int \Big[\phi(y)\log\frac{\diff\bar Q(y,\cdot)}{\diff Q(y,\cdot)}(y') - \l(y) \Big]\diff\bar Q(y,\diff y') + \int\l(y)\diff Q(y,\diff y')\\
    &= \ell(\phi(y),\l(y)) + \phi(y)\int\log\frac{\diff\bar Q(y,\cdot)}{\diff Q(y,\cdot)}(y') \diff\bar Q(y,\diff y'),
\end{align*}
such that
\begin{align*}
    &\int_E\int_B\ell(\tilde\phi(y,b),\tilde\l(y,b))\diff\nu_0(b)\diff\eta(y)\\
    &= \int_E\int_E\ell\Bigg(\frac{\phi(y)}{\l(y)}\frac{\bar Q(y,\diff y')}{Q(y,\diff y')}\Bigg)\l(y)Q(y,\diff y')\diff\eta(y)\\
    &= \int_E \ell(\phi(y),\l(y)) + \phi(y)\re(\bar Q(y,\cdot)\parallel Q(y,\cdot))\diff\eta(y).
\end{align*}

\end{proof}

\subsection*{Acknowledgements}
CA and PN were supported by Swedish Research Council (VR-2023-03484, VR-2018-07050). PN was also supported by the Wallenberg AI, Autonomous Systems and Software Program (WASP) funded by the Knut and Alice Wallenberg Foundation.

\bibliographystyle{plain}
\bibliography{references1}

@book {AG07,
     AUTHOR = {Asmussen, S. and Glynn, P.~W.},
     TITLE = {Stochastic simulation: Algorithms and analysis},
    EDITION = {First},
    SERIES = {Stochastic modelling and applied probability},
    PUBLISHER = {Springer},
   ADDRESS = {New York, NY},
      YEAR = {2007},
     PAGES = {vi+476},
      ISBN = {0-387-30679-7},
}

@article{andrieu2003intro,
  title={An introduction to MCMC for machine learning},
  author={Andrieu, C. and De Freitas, N. and Doucet, A. and Jordan, M. I.},
  journal={Machine learning},
  volume={50},
  number={1},
  pages={5--43},
  year={2003},
  publisher={Springer}
}

@article{Diaconis09,
  title={The markov chain monte carlo revolution},
  author={Diaconis, Persi},
  journal={Bulletin of the American Mathematical Society},
  volume={46},
  number={2},
  pages={179--205},
  year={2009}
}

@article{BKW09,
  title={Event-chain Monte Carlo algorithms for hard-sphere systems},
  author={Bernard, Etienne P and Krauth, Werner and Wilson, David B},
  journal={Physical Review E—Statistical, Nonlinear, and Soft Matter Physics},
  volume={80},
  number={5},
  pages={056704},
  year={2009},
  publisher={APS}
}

@article{PDW12,
  title={Rejection-free Monte Carlo sampling for general potentials},
  author={Peters, Elias AJF and De With, G},
  journal={Physical Review E—Statistical, Nonlinear, and Soft Matter Physics},
  volume={85},
  number={2},
  pages={026703},
  year={2012},
  publisher={APS}
}

@article{Mon16,
  title={Piecewise deterministic simulated annealing},
  author={Monmarch\'e, P.},
  journal={ALEA, Lat. Am. J. Probab. Math. Stat.},
  volume={13},
  pages={357--398},
  year={2016}
}

@article{AL21,
  title={Peskun--Tierney ordering for Markovian Monte Carlo: beyond the reversible scenario},
  author={Andrieu, Christophe and Livingstone, Samuel},
  journal={The Annals of Statistics},
  volume={49},
  number={4},
  pages={1958--1981},
  year={2021},
  publisher={Institute of Mathematical Statistics}
}

@article{Rey-Bellet2015,
  author = {Luc Rey-Bellet and Konstantinos Spiliopoulos},
 title = {Irreversible Langevin samplers and variance reduction: a large deviations approach},
 journal = {Nonlinearity},
 doi = {10.1088/0951-7715/28/7/2081},
 url = {https://dx.doi.org/10.1088/0951-7715/28/7/2081},
 year = {2015},
 publisher = {IOP Publishing},
 volume = {28},
 number = {7},
 pages = {2081}
 }

@article{Rey-BelletLuc2015Vrfi,
 author = {Rey-Bellet, Luc and Spiliopoulos, Konstantinos},
 address = {SEATTLE},
 copyright = {Copyright 2015 Elsevier B.V., All rights reserved.},
 issn = {1083-589X},
 journal = {Electronic communications in probability},
 language = {eng},
 number = {none},
 publisher = {Univ Washington, Dept Mathematics},
 title = {Variance reduction for irreversible Langevin samplers and diffusion on graphs},
 volume = {20},
 year = {2015}
 }

@article{Rey-BelletLuc2016ItCo,
 author = {Rey-Bellet, Luc and Spiliopoulos, Konstantinos},
 address = {New York},
 copyright = {Springer Science+Business Media New York 2016},
 issn = {0022-4715},
 journal = {Journal of statistical physics},
 language = {eng},
 number = {3},
 pages = {472-494},
 publisher = {Springer US},
 title = {Improving the Convergence of Reversible Samplers},
 volume = {164},
 year = {2016}
 }

@article{BierkensJoris2016NM,
author = {Joris Bierkens},
 address = {New York},
 journal = {Statistics and computing},
 language = {eng},
 number = {6},
 pages = {1213-1228},
 publisher = {Springer US},
 title = {Non-reversible {M}etropolis-{H}astings},
 volume = {26},
 year = {2016}
 }

@article{MN26,
  title={Large deviations for Independent Metropolis Hastings and Metropolis-adjusted Langevin algorithm},
  author={Milinanni, Federica and Nyquist, Pierre},
  journal={Bernoulli},
  volume={32},
  number={4},
  pages={2969--2998},
  year={2026},
  publisher={Bernoulli Society for Mathematical Statistics and Probability}
}

@article{Rosenthal03,
 author = {Rosenthal, J.~ S.},
 doi = {10.1198/016214503388619193},
 issn = {01621459},
 journal = {Journal of the American Statistical Association},
 number = {461},
 pages = {169--177},
 title = {{Asymptotic variance and convergence rates of nearly-periodic Markov chain Monte Carlo algorithms}},
 volume = {98},
 year = {2003}
 }

@article{VM20,
archivePrefix = {arXiv},
arxivId = {1807.02614},
author = {Vialaret, Marie and Maire, Florian},
doi = {10.1007/s11009-019-09766-w},
eprint = {1807.02614},
issn = {15737713},
journal = {Methodology and Computing in Applied Probability},
month = {feb},
pages = {1--39},
publisher = {Springer},
title = {{On the Convergence Time of Some Non-Reversible Markov Chain Monte Carlo Methods}},
year = {2020}
}

@article{BR08,
  title={Optimal scaling of Metropolis algorithms: Heading toward general target distributions},
  author={B{\'e}dard, Mylene and Rosenthal, Jeffrey S},
  journal={Canadian Journal of Statistics},
  volume={36},
  number={4},
  pages={483--503},
  year={2008},
  publisher={Wiley Online Library}
}

@article{FHP+10,
     AUTHOR = {Franke, B. and Hwang, C.-R. and Pai, H.-M. and Sheu, S.-J.},
      TITLE = {The behavior of the spectral gap under growing drift},
   JOURNAL = {Trans. Amer. Math. Soc.},
   FJOURNAL = {Transactions of the American Mathematical Society},
     VOLUME = {362},
       YEAR = {2010},
     NUMBER = {3},
      PAGES = {1325--1350},
       ISSN = {0002-9947},
   MRCLASS = {35P15 (60H30)},
   MRNUMBER = {2563731},
 MRREVIEWER = {Feng-Yu Wang},
       DOI = {10.1090/S0002-9947-09-04939-3},
       URL = {https://doi.org/10.1090/S0002-9947-09-04939-3}
 }

@article{FdSH+93,
  title={Convergence rates of the Gibbs sampler, the Metropolis algorithm and other single-site updating dynamics},
  author={Frigessi, Arnoldo and Stefano, Patrizia and Hwang, Chii-Ruey and Sheu, Shuenn-Jyi},
  journal={Journal of the Royal Statistical Society Series B: Statistical Methodology},
  volume={55},
  number={1},
  pages={205--219},
  year={1993},
  publisher={Oxford University Press}
}

@article{DupuisWu,
 author = {Dupuis, Paul and Wu, Guo-Jhen},
 title = {Analysis and Optimization of Certain Parallel Monte Carlo Methods in the Low Temperature Limit},
 journal = {Multiscale Modeling \& Simulation},
 volume = {20},
 number = {1},
 pages = {220-249},
 year = {2022},
 doi = {10.1137/21M1402029},
 URL = {https://doi.org/10.1137/21M1402029},
 eprint = {https://doi.org/10.1137/21M1402029}
 }

@article{ALPW26,
  title={Weak Poincar{\'e} Inequalities for Markov chains: theory and applications},
  author={Andrieu, Christophe and Lee, Anthony and Power, Sam and Wang, Andi Q},
  journal={The Annals of Applied Probability},
  volume={36},
  number={1},
  pages={46--107},
  year={2026},
  publisher={Institute of Mathematical Statistics}
}

@article{LW22,
author = {Jianfeng Lu and Lihan Wang},
title = {{On explicit ${L^{2}}$-convergence rate estimate for piecewise deterministic Markov processes in MCMC algorithms}},
volume = {32},
journal = {The Annals of Applied Probability},
number = {2},
publisher = {Institute of Mathematical Statistics},
pages = {1333 -- 1361},
year = {2022},
doi = {10.1214/21-AAP1710},
URL = {https://doi.org/10.1214/21-AAP1710}
}

@article{ADW21,
  title={Subgeometric hypocoercivity for piecewise-deterministic Markov process Monte Carlo methods},
  author={Andrieu, Christophe and Dobson, Paul and Wang, Andi Q},
  journal={Electronic Journal of Probability},
  volume={26},
  pages={1--26},
  year={2021},
  publisher={The Institute of Mathematical Statistics and the Bernoulli Society}
}

@article{VR22,
  title={A note on the polynomial ergodicity of the one-dimensional Zig-Zag process},
  author={Vasdekis, Giorgos and Roberts, Gareth O},
  journal={Journal of Applied Probability},
  volume={59},
  number={3},
  pages={895--903},
  year={2022},
  publisher={Cambridge University Press}
}

@article{VR23,
  title={Speed up zig-zag},
  author={Vasdekis, Giorgos and Roberts, Gareth O},
  journal={The Annals of Applied Probability},
  volume={33},
  number={6A},
  pages={4693--4746},
  year={2023},
  publisher={Institute of Mathematical Statistics}
}

@article{BKR25,
  title={Scaling of piecewise deterministic Monte Carlo for anisotropic targets},
  author={Bierkens, Joris and Kamatani, Kengo and Roberts, Gareth O},
  journal={Bernoulli},
  volume={31},
  number={3},
  pages={2323--2350},
  year={2025},
  publisher={Bernoulli Society for Mathematical Statistics and Probability}
}

@article{BKR22,
  title={High-dimensional scaling limits of piecewise deterministic sampling algorithms},
  author={Bierkens, Joris and Kamatani, Kengo and Roberts, Gareth O},
  journal={The Annals of Applied Probability},
  volume={32},
  number={5},
  pages={3361--3407},
  year={2022},
  publisher={JSTOR}
}

@article{ABR24,
  title={Large sample scaling analysis of the Zig-Zag algorithm for Bayesian inference},
  author={Agrawal, Sanket and Bierkens, Joris and Roberts, Gareth O},
  journal={Preprint, arXiv:2411.14983},
  year={2024}
}

@article {BNS21,
    AUTHOR = {Bierkens, Joris and Nyquist, Pierre and Schlottke, Mikola C.},
     TITLE = {Large deviations for the empirical measure of the zig-zag
              process},
   JOURNAL = {Ann. Appl. Probab.},
  FJOURNAL = {The Annals of Applied Probability},
    VOLUME = {31},
      YEAR = {2021},
    NUMBER = {6},
     PAGES = {2811--2843},
      ISSN = {1050-5164},
   MRCLASS = {60F10 (60J25)},
  MRNUMBER = {4350974},
       DOI = {10.1214/21-aap1663},
       URL = {https://doi.org/10.1214/21-aap1663},
}

@article{DL18,
title = {Large deviations for the empirical measure of a diffusion via weak convergence methods},
journal = {Stochastic Processes and their Applications},
volume = {128},
number = {8},
pages = {2581-2604},
year = {2018},
issn = {0304-4149},
doi = {https://doi.org/10.1016/j.spa.2017.09.020},
url = {https://www.sciencedirect.com/science/article/pii/S0304414917302491},
author = {Paul Dupuis and David Lipshutz},
}

@article{DL15,
author = {Paul Dupuis and Yufei Liu},
title = {{On the large deviation rate function for the empirical measures of reversible jump Markov processes}},
volume = {43},
journal = {The Annals of Probability},
number = {3},
publisher = {Institute of Mathematical Statistics},
pages = {1121 -- 1156},
year = {2015},
doi = {10.1214/13-AOP883},
URL = {https://doi.org/10.1214/13-AOP883}
}

@article{BRZ19,
author = {Joris Bierkens and Gareth O. Roberts and Pierre-Andr{\'e} Zitt},
title = {{Ergodicity of the zigzag process}},
volume = {29},
journal = {The Annals of Applied Probability},
number = {4},
publisher = {Institute of Mathematical Statistics},
pages = {2266 -- 2301},
year = {2019},
doi = {10.1214/18-AAP1453},
URL = {https://doi.org/10.1214/18-AAP1453}
}

@book {BD19,
    AUTHOR = {Budhiraja, Amarjit and Dupuis, Paul},
     TITLE = {Analysis and approximation of rare events},
    SERIES = {Probability Theory and Stochastic Modelling},
    VOLUME = {94},
      NOTE = {Representations and weak convergence methods},
 PUBLISHER = {Springer, New York},
      YEAR = {2019},
     PAGES = {xix+574},
      ISBN = {978-1-4939-9577-6; 978-1-4939-9579-0},
   MRCLASS = {60-02 (60F10 60H10 60H15 65C05)},
  MRNUMBER = {3967100},
MRREVIEWER = {Charles-Edouard Br\'{e}hier},
       DOI = {10.1007/978-1-4939-9579-0},
       URL = {https://doi.org/10.1007/978-1-4939-9579-0},
}

@book {Dupuis97,
     AUTHOR = {Dupuis, Paul and Ellis, Richard S.},
     TITLE = {A weak convergence approach to the theory of large deviations},
    EDITION = {First},
    SERIES = {Wiley series in probability and statistics},
    PUBLISHER = {John Wiley \& Sons, Inc.},
   ADDRESS = {New York, NY},
      YEAR = {1997},
     PAGES = {vii+479},
      ISBN = {0-471-07672-4},
}

@article{Bierkens17,
author = {Joris Bierkens and Gareth Roberts},
title = {{A piecewise deterministic scaling limit of lifted Metropolis–Hastings in the Curie–Weiss model}},
volume = {27},
journal = {The Annals of Applied Probability},
number = {2},
publisher = {Institute of Mathematical Statistics},
pages = {846 -- 882},
year = {2017},
doi = {10.1214/16-AAP1217},
URL = {https://doi.org/10.1214/16-AAP1217}
}

@article{Holderrieth21,
author = {Peter Holderrieth},
title = {{Cores for piecewise-deterministic Markov processes used in Markov chain Monte Carlo}},
volume = {26},
journal = {Electronic Communications in Probability},
number = {none},
publisher = {Institute of Mathematical Statistics and Bernoulli Society},
pages = {1 -- 12},
year = {2021},
doi = {10.1214/21-ECP430},
URL = {https://doi.org/10.1214/21-ECP430}
}

@book{davis93,
  author    = {Davis, M. H. A.},
  title     = {Markov Models and Optimization},
  publisher = {Chapman and Hall/CRC},
  address   = {London},
  year      = {1993},
  series    = {Monographs on Statistics and Applied Probability},
  volume    = {49},
  isbn      = {9780412314100},
  doi       = {10.1201/9780203748039},
  url       = {https://doi.org/10.1201/9780203748039}
}

@book{kallenberg21,
  author    = {Kallenberg, Olav},
  title     = {Foundations of Modern Probability},
  edition   = {3},
  publisher = {Springer},
  address   = {Cham},
  year      = {2021},
  series    = {Probability Theory and Stochastic Modelling},
  volume    = {99},
  isbn      = {978-3-030-61871-1},
  doi       = {10.1007/978-3-030-61871-1},
  url       = {https://doi.org/10.1007/978-3-030-61871-1}
}

@article{DV1975I,
author = {Donsker, M. D. and Varadhan, S. R. S.},
title = {Asymptotic evaluation of certain markov process expectations for large time, I},
journal = {Communications on Pure and Applied Mathematics},
volume = {28},
number = {1},
pages = {1-47},
doi = {https://doi.org/10.1002/cpa.3160280102},
eprint = {https://onlinelibrary.wiley.com/doi/pdf/10.1002/cpa.3160280102},
year = {1975}
}

@article{DV1975II,
author = {Donsker, M. D. and Varadhan, S. R. S.},
title = {Asymptotic evaluation of certain markov process expectations for large time, II},
journal = {Communications on Pure and Applied Mathematics},
volume = {28},
number = {2},
pages = {279-301},
doi = {https://doi.org/10.1002/cpa.3160280206},
eprint = {https://onlinelibrary.wiley.com/doi/pdf/10.1002/cpa.3160280206},
year = {1975}
}

@article{DV1976III,
author = {Donsker, M. D. and Varadhan, S. R. S.},
title = {Asymptotic evaluation of certain Markov process expectations for large time—III},
journal = {Communications on Pure and Applied Mathematics},
volume = {29},
number = {4},
pages = {389-461},
doi = {https://doi.org/10.1002/cpa.3160290405},
eprint = {https://onlinelibrary.wiley.com/doi/pdf/10.1002/cpa.3160290405},
year = {1976}
}

@book{FK2006,
  title={Large Deviations for Stochastic Processes},
  author={Feng, J. and Kurtz, T.G.},
  isbn={9780821841457},
  lccn={2006045899},
  series={Mathematical surveys and monographs},
  year={2006},
  publisher={American Mathematical Society}
}

@article{FBPR2018,
 ISSN = {08834237, 21688745},
 author = {Paul Fearnhead and Joris Bierkens and Murray Pollock and Gareth O. Roberts},
 journal = {Statistical Science},
 number = {3},
 pages = {386--412},
 publisher = {Institute of Mathematical Statistics},
 title = {Piecewise Deterministic Markov Processes for Continuous-Time Monte Carlo},
 volume = {33},
 year = {2018}
}

@article{DGM2020,
 ISSN = {10505164, 21688737},
 author = {Alain Durmus and Arnaud Guillin and Pierre Monmarché},
 journal = {The Annals of Applied Probability},
 number = {5},
 pages = {pp. 2069--2098},
 publisher = {Institute of Mathematical Statistics},
 title = {GEOMETRIC ERGODICITY OF THE BOUNCY PARTICLE SAMPLER},
 volume = {30},
 year = {2020}
}

@article{BC2018,
author = {Alexandre Bouchard-Côté and Sebastian J. Vollmer and Arnaud Doucet},
title = {The Bouncy Particle Sampler: A Nonreversible Rejection-Free Markov Chain Monte Carlo Method},
journal = {Journal of the American Statistical Association},
volume = {113},
number = {522},
pages = {855--867},
year = {2018},
publisher = {Taylor \& Francis},
doi = {10.1080/01621459.2017.1294075},
eprint = {https://doi.org/10.1080/01621459.2017.1294075}
}

@article{DLPD2012,
author = {Dupuis, Paul and Liu, Yufei and Plattner, Nuria and Doll, J. D.},
title = {On the Infinite Swapping Limit for Parallel Tempering},
journal = {Multiscale Modeling \& Simulation},
volume = {10},
number = {3},
pages = {986-1022},
year = {2012},
doi = {10.1137/110853145},
URL = {https://doi.org/10.1137/110853145},
eprint = {https://doi.org/10.1137/110853145},
}

@article{BL22,
author = {Joris Bierkens and Sjoerd M. Verduyn Lunel},
title = {{Spectral analysis of the zigzag process}},
volume = {58},
journal = {Annales de l'Institut Henri Poincaré, Probabilités et Statistiques},
number = {2},
publisher = {Institut Henri Poincaré},
pages = {827 -- 860},
year = {2022},
doi = {10.1214/21-AIHP1188},
URL = {https://doi.org/10.1214/21-AIHP1188}
}

@InProceedings{BGKR20,
  title = 	 {The Boomerang Sampler},
  author =       {Bierkens, Joris and Grazzi, Sebastiano and Kamatani, Kengo and Roberts, Gareth},
  booktitle = 	 {Proceedings of the 37th International Conference on Machine Learning},
  pages = 	 {908--918},
  year = 	 {2020},
  editor = 	 {III, Hal Daumé and Singh, Aarti},
  volume = 	 {119},
  series = 	 {Proceedings of Machine Learning Research},
  month = 	 {13--18 Jul},
  publisher =    {PMLR},
  url = 	 {https://proceedings.mlr.press/v119/bierkens20a.html},
}

@article{BS17,
 ISSN = {10505164},
 URL = {http://www.jstor.org/stable/26361544},
 author = {Nawaf Bou-Rabee and Jesús M. Sanz-Serna},
 journal = {The Annals of Applied Probability},
 number = {4},
 pages = {2159--2194},
 publisher = {Institute of Mathematical Statistics},
 title = {RANDOMIZED HAMILTONIAN MONTE CARLO},
 urldate = {2026-06-09},
 volume = {27},
 year = {2017}
}

@article{DCD19,
author = {George Deligiannidis and Alexandre Bouchard-C{\^o}t{\'e} and Arnaud Doucet},
title = {{Exponential ergodicity of the bouncy particle sampler}},
volume = {47},
journal = {The Annals of Statistics},
number = {3},
publisher = {Institute of Mathematical Statistics},
pages = {1268 -- 1287},
year = {2019},
doi = {10.1214/18-AOS1714},
URL = {https://doi.org/10.1214/18-AOS1714}
}

@book{IW81,
author = {Ikeda, Nobuyuki and Watanabe, Shinzō},
publisher = {North-Holland},
series = {North-Holland mathematics studies Vol. 24},
title = {Stochastic differential equations and diffusion processes},
year = {1981},
}

@book{EK86,
  address = {New York},
  author = {Ethier, Stewart N. and Kurtz, Thomas G.},
  isbn = {0-471-08186-8},
  pages = {x+534},
  publisher = {John Wiley \& Sons Inc.},
  series = {Wiley Series in Probability and Mathematical Statistics: Probability and Mathematical Statistics},
  title = {Markov processes -- characterization and convergence},
  year = 1986
}

@article{BFR19,
author = {Joris Bierkens and Paul Fearnhead and Gareth Roberts},
title = {{The Zig-Zag process and super-efficient sampling for Bayesian analysis of big data}},
volume = {47},
journal = {The Annals of Statistics},
number = {3},
publisher = {Institute of Mathematical Statistics},
pages = {1288 -- 1320},
year = {2019},
doi = {10.1214/18-AOS1715},
URL = {https://doi.org/10.1214/18-AOS1715}
}

@article{DHN00,
author = {Persi Diaconis and Susan Holmes and Radford M. Neal},
title = {{Analysis of a nonreversible Markov chain sampler}},
volume = {10},
journal = {The Annals of Applied Probability},
number = {3},
publisher = {Institute of Mathematical Statistics},
pages = {726 -- 752},
year = {2000},
doi = {10.1214/aoap/1019487508},
URL = {https://doi.org/10.1214/aoap/1019487508}
}

@article{MN24,
title = {A large deviation principle for the empirical measures of Metropolis–Hastings chains},
journal = {Stochastic Processes and their Applications},
volume = {170},
pages = {104293},
year = {2024},
issn = {0304-4149},
doi = {https://doi.org/10.1016/j.spa.2023.104293},
url = {https://www.sciencedirect.com/science/article/pii/S030441492300265X},
author = {Federica Milinanni and Pierre Nyquist},
}

@Article{DDN18,
author={Doll, J.
and Dupuis, P.
and Nyquist, P.},
title={A Large Deviations Analysis of Certain Qualitative Properties of Parallel Tempering and Infinite Swapping Algorithms},
journal={Applied Mathematics {\&} Optimization},
year={2018},
month={Aug},
day={01},
volume={78},
number={1},
pages={103-144},
issn={1432-0606},
doi={10.1007/s00245-017-9401-9},
url={https://doi.org/10.1007/s00245-017-9401-9}
}

\end{document}